\documentclass[reqno,11pt]{amsart}
\usepackage[T1]{fontenc}
\usepackage{lmodern}
\usepackage{graphicx}
\usepackage{etoolbox}

\patchcmd{\abstract}{\leftmargin3pc}{\leftmargin1.5pc}{}{}
\usepackage{amsmath,amssymb,amsthm,amscd,mathtools}
\usepackage[hidelinks,hypertexnames=false]{hyperref}

\DeclareMathAlphabet{\mathpzc}{OT1}{pzc}{m}{it}
\numberwithin{equation}{section}

\newtheorem{theorem}{Theorem}[section]
\newtheorem{corollary}[theorem]{Corollary}

\newtheorem{proposition}[theorem]{Proposition}
\newtheorem{lemma}[theorem]{Lemma}
\theoremstyle{definition}

\theoremstyle{remark}
\newtheorem{remark}[theorem]{Remark}

\newcommand{\CC}{\mathbb C}
\newcommand{\HH}{\mathbb H}

\newcommand{\RR}{\mathbb R}

\newcommand{\Fstar}{F^*}

\newcommand{\GaG}{\Gamma\backslash G}

\DeclareMathOperator{\SL}{SL}

\DeclareMathOperator{\SO}{SO}

\DeclareMathOperator{\supp}{supp}
\DeclareMathOperator{\core}{core}
\DeclareMathOperator{\hull}{hull}
\DeclareMathOperator{\vol}{vol}

\DeclareMathOperator{\diam}{diam}

\newcommand{\BR}{\mathrm{BR}}
\newcommand{\BMS}{\mathrm{BMS}}

\newcommand{\wstar}{weak$^*$}

\newcommand{\be}{\begin{equation}}
\newcommand{\ee}{\end{equation}}

\title[Critical exponents and equidistribution]{Critical exponents and equidistribution of geodesic submanifolds in infinite volume}
\author{Hee Oh}
\address{Department of Mathematics, Yale University, New Haven, CT 06520-8283, USA}
\email{hee.oh@yale.edu}
\thanks{The author is partially supported by NSF grant DMS-2450703.}
\date{}

\begin{document}
\begin{abstract}
Let $M=\Gamma\backslash\HH^3$ be an oriented convex cocompact hyperbolic three-manifold of infinite volume whose convex core has nonempty interior and totally geodesic boundary. Its limit set $\Lambda$ is a round Sierpi\'nski carpet of Hausdorff dimension $\delta\in(1,2)$. Almost every circle separating $\Lambda$ meets it in a set of dimension $\delta-1$, whereas only countably many such circles have closed $\Gamma$-orbits.

Let $C_j$ represent pairwise distinct closed $\Gamma$-orbits of separating circles, and let $S_j$ be the corresponding totally geodesic surfaces in $M$. If $\delta>\tfrac32+\theta$, we prove that their critical exponents $s_j$ satisfy
$$
  s_j=\dim_{\mathrm H}(\Lambda\cap C_j)\to\delta-1.
$$
Here $\theta$ is an exponent toward the Ramanujan conjecture for $\mathrm{GL}_2$; one may take $\theta=7/64$ and, conjecturally, $\theta=0$. We also find a sequence of closed geodesics in $M$ with trivial holonomy whose frame lifts, however chosen, equidistribute with respect to the ambient Bowen--Margulis--Sullivan measure.

Both results follow from an infinite-volume analogue of the Mozes--Shah theorem. Building on Miller's equidistribution theorem for Haar measures, we prove that under the same hypothesis, the Burger--Roblin and Bowen--Margulis--Sullivan measures of the $S_j$ equidistribute in the frame bundle of $M$.

More generally, for $2\leq d<n$, we prove equidistribution and convergence of the critical exponents to $\delta-(n-d)$ along any sequence of distinct maximal properly immersed totally geodesic $d$-submanifolds meeting the interior of the convex core of such an $n$-manifold. No further restriction on $\delta$ is needed for $d\geq4$; for $d=2,3$ we impose explicit lower bounds on $\delta$.
\end{abstract}

\maketitle

\tableofcontents

\section{Introduction}
We begin in dimension three. Let $M=\Gamma\backslash\HH^3$ be an oriented convex cocompact hyperbolic three-manifold of infinite volume whose convex core has nonempty interior and totally geodesic boundary. The limit set $\Lambda\subset\mathbb S^2$ is a \emph{round Sierpi\'nski carpet}: its complement is a dense union of round open disks with pairwise disjoint closures. Write $\delta=\dim_{\mathrm H}\Lambda$, so that $1<\delta<2$.

\begin{figure}[t]
\centering
\includegraphics[width=7cm]{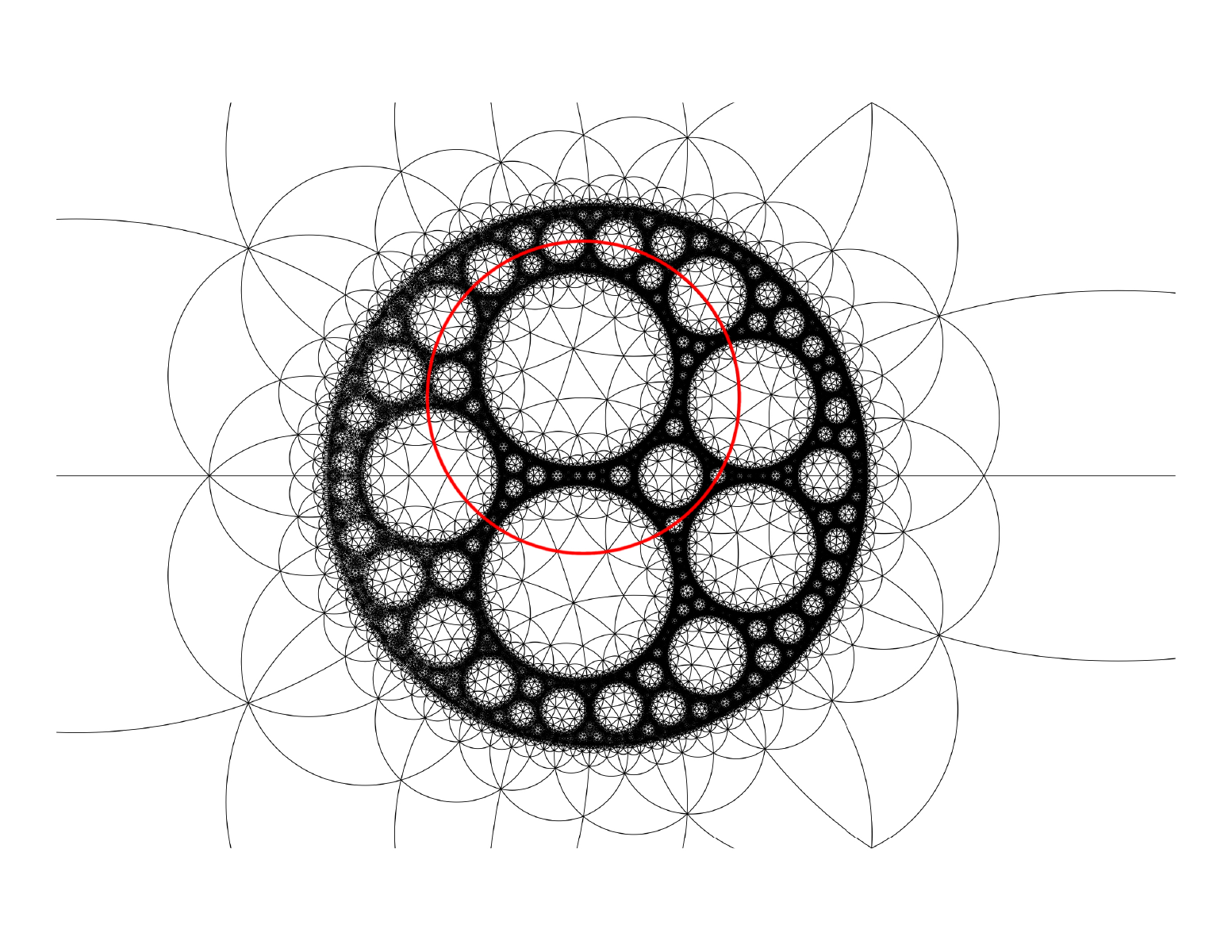}
\caption{A closed $\Gamma$-orbit of a separating circle $C$ (in red).}
\label{fig:closed-orbit}
\end{figure}

A circle $C\subset\mathbb S^2$ \emph{separates} $\Lambda$ if both components of $\mathbb S^2\smallsetminus C$ meet $\Lambda$. For almost every separating circle $C$,
$$
  \dim_{\mathrm H}(\Lambda\cap C)=\delta-1
$$
(see Lemma~\ref{lem:typical}). Among separating circles, there are only countably many closed $\Gamma$-orbits \cite{MMO,MMO2}. They correspond bijectively to the images of properly immersed totally geodesic surfaces in $M$ meeting the interior of the convex core (Section~\ref{sec:prelim}). Figure~\ref{fig:closed-orbit}, due to C.~McMullen, shows one such orbit.
Let $C_j$ be separating circles with pairwise distinct closed $\Gamma$-orbits, and let $S_j$ be the corresponding surfaces. If $\delta>\tfrac32+\theta$, we prove that their critical exponents $s_j$ satisfy
$$
  s_j=\dim_{\mathrm H}(\Lambda\cap C_j)\to\delta-1.
$$
Here $\theta\in[0,1/2)$ is an exponent toward the Ramanujan conjecture for $\mathrm{GL}_2$. One may take $\theta=7/64$ \cite[Theorem~1]{BB} and, conjecturally, $\theta=0$.

Under the same hypothesis, we can choose closed geodesics $\gamma_j\subset S_j$ with trivial holonomy in $M$ so that every sequence of frame lifts of the $\gamma_j$ equidistributes with respect to the Bowen--Margulis--Sullivan measure on the frame bundle of $M$ (Theorem~\ref{th:trivial-holonomy}).

\subsection*{Critical exponents in arbitrary dimension}

A circle separates $\Lambda$ if and only if the geodesic plane it bounds meets the interior of the convex hull of $\Lambda$. This formulation extends naturally to arbitrary codimension.

Let $M=\Gamma\backslash\HH^n$ satisfy the same assumptions as above, now with $n\geq3$. We retain the notation $\Lambda$ for the limit set of $\Gamma$ and $\delta$ for its Hausdorff dimension, which equals the critical exponent of $\Gamma$ \cite{SulDensity}. Recall that $n-2<\delta<n-1$ (Section~\ref{sec:prelim}). We write $M^*$ for the interior of $\core(M)$.

Fix $2\leq d<n$. A totally geodesic $d$-plane $P$ in $\HH^n$ and its ideal boundary $\partial_\infty P$ in $\mathbb S^{n-1}$ both have codimension $n-d$. For almost every such $P$ meeting the interior of $\hull(\Lambda)$, we have
$$
  \dim_{\mathrm H}(\Lambda\cap\partial_\infty P)=\delta-(n-d),
$$
where ``almost every'' is with respect to the $\SO^\circ(n,1)$-invariant measure on the space of $d$-planes in $\HH^n$ (Lemma~\ref{lem:typical}).

By a \emph{closed $d$-plane} in $M$, we mean the image of a proper totally geodesic immersion of a connected complete hyperbolic $d$-manifold into $M$. Only countably many closed $d$-planes meet $M^*$ \cite{MMO,MMO2,LO}. A closed $d$-plane is called \emph{maximal} if it is contained in no closed $k$-plane with $d<k<n$.

Let $S_j\subset M$ be a sequence of distinct maximal closed $d$-planes meeting $M^*$. Write $s_j$ for the critical exponent of $S_j$ and $C_j$ for the ideal boundary of a lift of $S_j$ to $\HH^n$. As in dimension three,
$$
  s_j=\dim_{\mathrm H}(\Lambda\cap C_j).
$$
Our first theorem compares $s_j$ with the typical value $\delta-(n-d)$. For $d=2,3$, we use the exponent $\theta$ introduced above. The precise hypothesis on $\theta$ is given in Section~\ref{sec:nonconcentration}.

\begin{theorem}[Critical exponents]\label{th:dimension}
If $d\geq4$, then
$$
  s_j\to\delta-(n-d).
$$
For $d=2,3$, the same conclusion holds under the respective assumptions
\begin{equation}\label{eq:low-dim}
  \begin{cases}
    \delta>n-\tfrac32+\theta & \text{if } d=2,\\
    \delta>n-2+2\theta & \text{if } d=3.
  \end{cases}
\end{equation}
\end{theorem}

The lower bound holds more generally. If $\delta-(n-d)>(d-1)/2$, then
$$
  \liminf_{j\to\infty}s_j\geq\delta-(n-d).
$$
Since $\delta>n-2$, this hypothesis is automatic for $d\geq3$. For $d=2$, it amounts to $\delta>n-\tfrac32$. For $d=2,3$, we also obtain the upper bounds
\begin{equation}\label{eq:exponent-upper-low}
  \limsup_{j\to\infty} s_j\leq
  \begin{cases}
    \max\{\delta-(n-2),\,\tfrac12+\theta\} & \text{if } d=2,\\
    \max\{\delta-(n-3),\,1+2\theta\} & \text{if } d=3.
  \end{cases}
\end{equation}
The lower bound is proved in Section~\ref{sec:spherical} and the upper bounds in Section~\ref{sec:br}.

For hypersurfaces, maximality is automatic. In particular, if $n\geq5$, the critical exponents of any sequence of distinct closed geodesic hypersurfaces meeting $M^*$ tend to $\delta-1$.

In every dimension $n\geq3$, McMullen's construction described in \cite[Section~6]{Magee} gives manifolds $M$ as above with $\delta$ arbitrarily close to $n-1$. Each such $M$ covers a compact arithmetic hyperbolic manifold containing a closed geodesic hypersurface. By density of the commensurator of the ambient lattice, the union of closed geodesic hypersurfaces in the latter manifold is dense. Lifting these hypersurfaces to $M$, we obtain infinitely many distinct closed geodesic hypersurfaces meeting $M^*$.

\subsection*{Equidistribution}
We deduce Theorem~\ref{th:dimension} from the equidistribution of the Burger--Roblin measures of the $S_j$ in the frame bundle of $M$. In dimension three, the equidistribution of their Bowen--Margulis--Sullivan measures yields the result on closed geodesics stated above. Our second theorem is an infinite-volume analogue of the theorem of Mozes and Shah \cite{MS}.

Set
$$
  G=\SO^\circ(n,1),\qquad H=\SO^\circ(d,1)\times\SO(n-d).
$$
We identify the oriented frame bundle of $M$ with $\GaG$ and write $p:\GaG\to M$ for the basepoint projection. For $x\in\GaG$, the first $d$ vectors of $x$ determine the $d$-plane $p(xH)$. An orientation of a lift of $S_j$ to $\HH^n$ determines a closed $H$-orbit $y_jH\subset\GaG$ with $p(y_jH)=S_j$.

In addition to the Haar measure $m_j$ on $y_jH$, we consider two measures constructed from the intrinsic Patterson--Sullivan density of $S_j$: the Burger--Roblin (BR) measure $m_j^{\BR}$ and the Bowen--Margulis--Sullivan (BMS) measure $m_j^{\BMS}$ (Section~\ref{sec:prelim}). Write $m$, $m^{\BR}$ and $m^{\BMS}$ for the corresponding measures on $\GaG$. Whereas $m$ and $m^{\BR}$ are infinite, $m^{\BMS}$ is finite. We normalize all six measures to give mass one to the frames over $\core(M)$. On $y_jH$, these are precisely the frames over $\core(S_j)$, by \eqref{eq:surface-core}. Denote by $\Fstar$ the open set of frames whose associated $d$-planes meet the interior of the convex core:
$$
  \Fstar=\{x\in\GaG:p(xH)\cap M^*\ne\emptyset\}.
$$
Since each $S_j$ meets $M^*$, we have $y_jH\subset\Fstar$.

\begin{theorem}[Equidistribution]\label{th:main}
For any sequence of distinct maximal closed $d$-planes $S_j$ meeting $M^*$, we have
$$
  m_j\to\mathbf1_{\Fstar}\,m.
$$
If $d\geq4$, or if $d\in\{2,3\}$ and the corresponding inequality in \eqref{eq:low-dim} holds, then
$$
  m_j^{\BR}\to m^{\BR},\qquad m_j^{\BMS}\to m^{\BMS}.
$$
All three limits are taken in the \wstar\ topology on Radon measures on $\GaG$.
\end{theorem}

In finite volume, $\Fstar=\GaG$ and both the BR and BMS measures coincide with Haar probability on each $y_jH$ and on $\GaG$. Thus all three assertions reduce to $m_j\to m$, which is a consequence of the Mozes--Shah theorem \cite{MS}.

In infinite volume, the topological counterpart of Theorem~\ref{th:main} was proved by McMullen--Mohammadi--Oh \cite{MMO,MMO2} in dimension three and by Lee--Oh \cite[Theorem~1.7]{LO} in arbitrary dimensions: every sequence of distinct maximal closed $d$-planes meeting $M^*$ becomes dense in $M$, and only finitely many maximal closed $d$-planes are compact. For a generalization of
the finiteness assertion to geometrically finite rank-one
manifolds, see \cite[Theorem~1.4]{LO2}.

Miller \cite[Corollary~1.3]{Miller} obtained a measure-theoretic refinement of this density theorem. After averaging over the two orientations of each plane, he proved Haar equidistribution on $\Fstar$ up to a multiplicative constant. In Section~\ref{sec:full-haar}, we deduce the first assertion of Theorem~\ref{th:main} by removing this average, determining the constant and showing that no mass accumulates on the boundary of $\Fstar$.

Miller used his equidistribution theorem to prove that the existence of such a sequence forces $\Gamma$ to be contained in an arithmetic lattice~\cite[Theorem~1.1]{Miller}. This answers a question raised by the author \cite[Remark~7.5(3)]{Oh} and provides an infinite-volume analogue of the arithmeticity theorem of Margulis--Mohammadi \cite{MM} for closed hyperbolic three-manifolds and Bader--Fisher--Miller--Stover \cite{BFMS} for finite-volume hyperbolic manifolds in arbitrary dimension.

Of the three measures, the BR measure is distinguished by its behavior under the frame flow. Whereas the Haar and BMS measures are invariant, the BR measure is rescaled by a factor determined by the critical exponent and the dimension. Consequently, BR equidistribution determines the limit of the critical exponents $s_j$ and hence of the Hausdorff dimensions of the slices $\Lambda\cap C_j$. We deduce Theorem~\ref{th:dimension} from Theorem~\ref{th:main} in Section~\ref{sec:br}.

\subsection*{Cusps and small $\delta$}
In the presence of cusps, the critical exponents of closed planes can stay below the typical value $\delta-(n-d)$. The Apollonian orbifold $M_{\mathcal A}$ has totally geodesic convex core boundary, a rank-one cusp and critical exponent $\delta_{\mathcal A}=1.305686\ldots$ \cite[Theorem~1.1]{VW}. Zhang \cite[Section~10]{Zhang} constructs a sequence of closed geodesic planes meeting the core interior whose convex cores are pairs of pants with one boundary length fixed and the other two tending to infinity. By \cite[Proposition~A.4]{BHMM}, their critical exponents tend to $0$, which is less than $\delta_{\mathcal A}-1$. Zhang also shows that these planes accumulate only on a finite union of closed planes with virtually abelian fundamental groups. Hence no rescaling of their Haar, BR or BMS measures converges to the corresponding measure of $M_{\mathcal A}$.

There are also convex cocompact hyperbolic three-manifolds with totally geodesic convex core boundary and $1<\delta<3/2$ \cite[Proposition~5.1]{DSV}. For a sequence of distinct closed geodesic planes meeting $M^*$ in such a manifold, we do not know whether $s_j\to\delta-1$, or even whether $\liminf_j s_j\geq\delta-1$.

\subsection*{Idea of the proof}

We first strengthen Miller's equidistribution theorem \cite[Corollary~1.3]{Miller}. Using his ergodicity theorem \cite[Proposition~4.11]{Miller}, we deduce that every \wstar\ limit of $m_j$ is a multiple of $m$ on $\Fstar$. Since the limit gives no mass to frames based on $\partial\core(M)$, the normalization over the core shows that this constant is one. To obtain
\begin{equation}\label{haar}
  m_j\to\mathbf1_{\Fstar}\,m \qquad\text{on all of }\GaG,
\end{equation}
it remains to rule out accumulation of mass on $\partial\Fstar$. We do so by a reflection argument comparing the two sides of $\partial\core(M)$.

We now assume the hypotheses of Theorem~\ref{th:main} for BR and BMS equidistribution. As a first consequence of \eqref{haar}, we prove that
$$
  \liminf_j s_j\geq\delta-(n-d)>(d-1)/2
$$
(Corollary~\ref{lem:lower}). Discarding finitely many terms, we may therefore assume that $s_j>(d-1)/2$ for all $j$. By Sullivan's theorem \cite{Sullivan}, the bottom of the $L^2$ spectrum of the Laplacian on $S_j$ is then the simple isolated eigenvalue $s_j(d-1-s_j)$. Let $\phi_j$ denote the corresponding positive eigenfunction, called the \emph{base eigenfunction}, regarded also as a $K_H$-invariant function on $y_jH$ and normalized by $\|\phi_j\|_{L^2(m_j)}=1$. Write
$$
  \mathsf{Av}(\phi_j)=\frac{1}{\vol_j(\core(S_j))} \int_{\core(S_j)}\phi_j\,d\vol_j
$$
for its average over the core, where $d\vol_j$ denotes hyperbolic volume on $S_j$.

At the heart of our approach are two averaging identities relating the three geometric measures:
$$
  m_j^{\BR}*dk_H=\frac{\phi_j}{\mathsf{Av}(\phi_j)}\,m_j,\qquad m_j^{\BMS}*\mu^U_{s_j}=\mathsf{Av}(\phi_j)\,\phi_j\,m_j^{\BR}.
$$
Here $*$ denotes convolution on the right, $dk_H$ is Haar probability on $K_H=K\cap H$, where $K=\SO(n)$, and $\mu^U_{s_j}$ is the probability measure on the contracting horospherical subgroup $U\simeq\RR^{d-1}$ of $H$ proportional to $(1+|r|^2)^{-s_j}\,dr$.

We use the first identity to pass from Haar to BR equidistribution and the second from BR to BMS equidistribution. In each step, we identify every subsequential limit by studying its average. For this, we prove the following two estimates (Proposition~\ref{prop:br-mean}):
\begin{align}
  &\inf_j\mathsf{Av}(\phi_j)>0, \label{one}\\
  & \sup_j\|\phi_j\|_{L^p(m_j)}<\infty \quad\text{for some }p>2. \label{two}
\end{align}

Since $\|\phi_j\|_{L^2(m_j)}=1$, \eqref{one} gives a uniform $L^2(m_j)$ bound for the densities of $m_j^{\BR}*dk_H$. Similarly, \eqref{two} gives a uniform $L^{p-1}(m_j^{\BR})$ bound for the densities of $m_j^{\BMS}*\mu^U_{s_j}$. Indeed,
$$
  \int_{y_jH}(\mathsf{Av}(\phi_j)\,\phi_j)^{p-1}\,dm_j^{\BR} =\mathsf{Av}(\phi_j)^{p-2}\int_{y_jH}\phi_j^p\,dm_j,
$$
and $\mathsf{Av}(\phi_j)\leq1$ by Cauchy--Schwarz.

Together with Haar equidistribution, \eqref{one} implies that the $m_j^{\BR}$ are uniformly bounded on compact sets and that every \wstar\ limit of $m_j^{\BR}*dk_H$ has an $L^2$ density with respect to $m$. Using the spectrum of the $H$-action on $L^2(m)$, we show that this density coincides with that of $m^{\BR}*dk_H$.

For BMS equidistribution, absolute continuity alone suffices. Since $p-1>1$, we deduce from H\"older's inequality, \eqref{two} and BR equidistribution that every \wstar\ limit of $m_j^{\BMS}*\mu^U_{s_j}$ is absolutely continuous with respect to $m^{\BR}$.

We now explain how to identify the two limits.

\smallskip\noindent\emph{From Haar to BR.}
Let $A=\{a_t:t\in\RR\}<H$ be the one-parameter diagonalizable subgroup for which $x\mapsto xa_t$ is the frame flow on $\GaG$. For a right $K_H$-invariant function $f$ on $\GaG$, the averaging operator over the double coset $K_Ha_tK_H$ is given by
$$
  {\mathsf T}_tf(x)=\int_{K_H}f(xka_t)\,dk_H(k).
$$
On $S_j$, we have
$$
  {\mathsf T}_t\phi_j=\varphi_{s_j}(t)\phi_j,
$$
where $\varphi_s$ is the spherical function on $\HH^d$ with eigenvalue $s(d-1-s)$, normalized by $\varphi_s(0)=1$.

When $\delta-(n-d)>(d-1)/2$, as in our setting, we deduce from the Roblin--Winter mixing formula (Theorem~\ref{th:winter}) that $\delta-(n-d)$ is the largest real spherical parameter of the $H$-action on $L^2(m)$ and that the corresponding eigenspace in $L^2(m)^{K_H}$ is spanned by the density $\phi_*$ of $m^{\BR}*dk_H$ with respect to $m$ (Proposition~\ref{lem:spec}). Using \eqref{haar} to compare spherical averages on $y_jH$ and on $\GaG$, we deduce that $\liminf_j s_j\geq\delta-(n-d)$.

Let $\nu$ be any \wstar\ limit of $m_j^{\BR}$ and write
$$
  \nu*dk_H=\phi_\infty\,m,\qquad \phi_\infty\in L^2(m)^{K_H}.
$$
Passing to a further subsequence, suppose that $s_j\to s$. By the lower bound above, $s\geq\delta-(n-d)$. On the other hand, we deduce from the eigenfunction equation for $\phi_j$ and the self-adjointness of ${\mathsf T}_t$ that
$$
  {\mathsf T}_t\phi_\infty=\varphi_s(t)\phi_\infty \qquad(t>0).
$$
Since $\phi_\infty\ne0$ and $\delta-(n-d)$ is the largest real spherical parameter of $L^2(m)$, it follows that $s=\delta-(n-d)$. By the one-dimensionality of the corresponding eigenspace and our normalization over the core, we conclude that $\phi_\infty=\phi_*$, or equivalently,
$$
  \nu*dk_H=m^{\BR}*dk_H.
$$
In view of the invariance and scaling properties inherited from the $m_j^{\BR}$, the injectivity of the Poisson transform (Corollary~\ref{lem:poisson}) now gives $\nu=m^{\BR}$. The convergence of the critical exponents can also be read off by comparing how the frame flow rescales the BR measures (Section~\ref{sec:br}).

\smallskip\noindent\emph{From BR to BMS.}
Suppose that $m_j^{\BMS}\to\varrho$ along a subsequence. Since $s_j\to\delta-(n-d)$, we obtain
$$
  m_j^{\BMS}*\mu^U_{s_j}\to\varrho*\mu^U_{\delta-(n-d)}.
$$

As explained above, this limit is absolutely continuous with respect to $m^{\BR}$. This enables us to apply the Roblin--Winter mixing formula to deduce that, as $t\to\infty$,
$$
  (a_t)_*(\varrho*\mu^U_{\delta-(n-d)})\to m^{\BMS}.
$$
On the other hand, since $\varrho$ is $A$-invariant and $a_{-t}ua_t\to e$ for every $u\in U$, we have $(a_t)_*(\varrho*\mu^U_{\delta-(n-d)})\to\varrho $ and hence $\varrho=m^{\BMS}$.

\smallskip\noindent\emph{Estimates on the base eigenfunctions.}
Using Miller's arithmeticity theorem, we show that, after passing to a fixed finite cover of $M$ and lifting the $S_j$, there are coverings $\sigma_j:S_j\to T_j$ onto finite-volume congruence hyperbolic $d$-manifolds of simplest type. By Bergeron--Clozel \cite{BC} for $d\geq4$ and the bound toward the Ramanujan conjecture for $\mathrm{GL}_2$ with exponent $\theta$ for $d=2,3$, the nonzero spectrum of the Laplacian on each $T_j$ is bounded below by
\begin{equation}\label{ls}
  \lambda_*=
  \begin{cases}
    \tfrac14-\theta^2 & d=2,\\
    1-4\theta^2 & d=3,\\
    d-2 & d\geq4.
  \end{cases}
\end{equation}

Our hypotheses on $\delta$ ensure that the base eigenvalues $\lambda_j=s_j(d-1-s_j)$ of the $S_j$ lie uniformly below the nonzero spectrum of the $T_j$. Indeed, the lower bound for $\liminf_j s_j$ gives
$$
  \limsup_j\lambda_j \leq(\delta-(n-d))(n-1-\delta)<\lambda_*.
$$
We exploit this strict inequality twice. The spectral bound on $T_j$ yields a uniform $L^p$ bound for $\phi_j$ for some $p>2$, whereas the same spectral bound on the ends of $S_j$ ensures that a fixed proportion of its $L^2$ mass lies in the core of $S_j$.

For the first assertion, observe that the Rayleigh quotient of $\phi_j^{p/2}$ remains uniformly below $\lambda_*$ for $p>2$ sufficiently close to two, since
$$
  \frac{\|\nabla(\phi_j^{p/2})\|_2^2} {\|\phi_j^{p/2}\|_2^2} =\frac{p^2}{4(p-1)}\lambda_j.
$$
Since $p^2/(4(p-1))\to1$ as $p\to2$, we may choose $p>2$ sufficiently close to two that these quotients remain uniformly below $\lambda_*$. The same holds for the function
$$
  v_j(y)=\left(\sum_{\sigma_j x=y}\phi_j(x)^p\right)^{1/2} \qquad(y\in T_j).
$$
The spectral bound on $T_j$ therefore gives
$$
  \int_{S_j}\phi_j^p\,d\vol_j =\int_{T_j}v_j^2\,d\vol_{T_j} \ll\frac1{\vol(T_j)} \left(\int_{T_j}v_j\,d\vol_{T_j}\right)^2.
$$
The $L^2$ normalization of $\phi_j$ and the volume comparison $\vol_j(\core(S_j))\ll\vol(T_j)$ then yield \eqref{two}.

For the second assertion, we prove that
$$
  \lambda_*\int_{S_j\smallsetminus\core(S_j)}\phi_j^2\,d\vol_j \leq\int_{S_j\smallsetminus\core(S_j)} |\nabla\phi_j|^2\,d\vol_j.
$$
It follows that the proportion of the $L^2$ mass of $\phi_j$ in the core is at least $1-\lambda_j/\lambda_*$, which is bounded away from zero. Together with \eqref{two}, this gives \eqref{one} by H\"older's inequality.
\subsection*{Acknowledgments}
When I read Miller's paper \cite{Miller}, it occurred to me that the relations among Haar, Burger--Roblin and Bowen--Margulis--Sullivan measures should make it possible to deduce equidistribution of the latter two from his theorem for Haar measures. I worked out the details and a first draft with the help of ChatGPT Astra, and then completely reorganized and rewrote the paper. I would like to thank Sam Edwards, Dongryul Kim and Minju Lee for useful conversations on related topics.

\section{Closed planes, measures and mixing}\label{sec:prelim}

Throughout the paper, convergence of Radon measures is understood in the \wstar\ topology, that is, against continuous compactly supported functions.

\subsection*{Closed planes and closed orbits}
We use the upper half-space model of $\HH^n$, with $o=(0,1)$. The group $G=\SO^\circ(n,1)$ acts by orientation-preserving isometries on $\HH^n$ and simply transitively on its oriented orthonormal frames. Fix a reference frame $F_0$ at $o$ whose first vector points upwards, toward $\infty$, and whose next $d-1$ vectors point along the first $d-1$ horizontal coordinate axes. The map $g\mapsto g_*F_0$ identifies $G$ with the oriented frame bundle of $\HH^n$.

Let $\Gamma<G$ be a torsion-free discrete subgroup and $M=\Gamma\backslash\HH^n$. Under the identification above, the action of $\Gamma$ on frames is left multiplication, and we obtain an identification of $\Gamma\backslash G$ with the oriented frame bundle of $M$. From now on we assume that $M$ is convex cocompact of infinite volume, and that its convex core has nonempty interior and totally geodesic boundary.

We identify $\HH^d=\RR^{d-1}\times\RR_{>0}$ with the corresponding subspace of $\HH^n$. Write $\pi:\HH^n\to M$ for the quotient map, so that $p([g])=\pi(go)$. The stabilizer of the oriented reference plane $\HH^d$ is
$$
  H=\SO^\circ(d,1)\times\SO(n-d).
$$
For $g\in G$, set
$$
  \tilde P_g=g\HH^d,\qquad P_g=\pi(\tilde P_g)=p([g]H),\qquad C_g=\partial_\infty\tilde P_g.
$$
Thus $G/H$ is the space of oriented $d$-planes, or equivalently of oriented round $(d-1)$-spheres in $\mathbb S^{n-1}$.

Lifting to $G$ and using \cite[Proposition~3.9(1)]{LO} gives
$$
  \Gamma C_g\text{ is closed}\ \Longleftrightarrow\
  [g]H\text{ is closed}\ \Longleftrightarrow\
  P_g\text{ is properly immersed}.
$$

For the rest of the paper, choose $g_j\in G$ so that the planes $P_{g_j}$ are pairwise distinct maximal closed $d$-planes meeting $M^*$. By \cite[Theorem~1.7(3)]{LO} (see also
\cite[Theorem~1.4]{LO2}), only finitely many of these
planes are compact. Discarding them, we assume until Section~\ref{sec:holonomy} that each $P_{g_j}$ is noncompact. Each $C_{g_j}$ contains at least two points of $\Lambda$ \cite[(4-4)--(4-5)]{LO}. Replacing $g_j$ by another element of $g_jH$ if necessary, we may assume that $g_j(0),g_j(\infty)\in\Lambda$. Set
$$
  C_j=C_{g_j},\quad y_j=[g_j],\quad \widehat\Delta_j=g_j^{-1}\Gamma g_j\cap H,\quad \Delta_j=\operatorname{pr}_1(\widehat\Delta_j)<\SO^\circ(d,1).
$$
Since the second factor of $H$ is compact, $\Delta_j$ is discrete and the kernel of the projection on $\widehat\Delta_j$ is finite, hence trivial by torsion-freeness. We have
$$
  \begin{aligned}
    y_jH&\simeq\widehat\Delta_j\backslash H,\qquad S_j=\Delta_j\backslash\HH^d,\\
    \iota_j &: S_j\to M,\quad [z]\mapsto\pi(g_jz),\qquad \iota_j(S_j)=P_{g_j}.
  \end{aligned}
$$
The subgroup $g_j\widehat\Delta_jg_j^{-1}$ consists of the elements of $\Gamma$ preserving $\tilde P_{g_j}$ and its orientation. Hence it has index at most two in $\operatorname{Stab}_\Gamma(\tilde P_{g_j})$. In the index-two case, $S_j$ is the orientation double cover of the immersed submanifold. From now on, $S_j$ denotes this hyperbolic manifold, and $P_{g_j}=\iota_j(S_j)$ its image in $M$.

Let $K=\SO(n)$ be the stabilizer of $o$ in $G$ and $M_0=\SO(n-1)$ the stabilizer of the first vector of the reference frame $F_0$. Set
$$
  \begin{aligned}
    K_H&=K\cap H=\SO(d)\times\SO(n-d),\\
    M_H&=M_0\cap H=\SO(d-1)\times\SO(n-d).
  \end{aligned}
$$
Then $y_jH/K_H=S_j$ and $y_jH/M_H=\operatorname{T}^1 S_j$.

\subsection*{Convex cores and limit sets}
Let $\hull(\Lambda)$ denote the convex hull of $\Lambda$ in $\HH^n$, so that
$$
  \core(M)=\Gamma\backslash\hull(\Lambda).
$$
The complement of $\hull(\Lambda)$ is a disjoint union of open half-spaces bounded by the lifts of $\partial\core(M)$. The corresponding open balls at infinity are the components of $\mathbb S^{n-1}\smallsetminus\Lambda$.

By \cite[Theorem~6.2 and its proof]{MMO} in dimension three and \cite[Propositions~3.9 and~4.7]{LO} in general, each $S_j$ is convex cocompact and
\begin{equation}\label{eq:surface-core}
  g_j\Lambda_{\Delta_j}=\Lambda\cap C_j,\qquad \core(S_j)=\iota_j^{-1}(\core(M)).
\end{equation}
For the second equality, note that the complementary half-spaces of $\hull(\Lambda)$ that meet $\tilde P_{g_j}$ cut out precisely the complementary half-spaces of the convex hull of $\Lambda\cap C_j$ in $\tilde P_{g_j}$. In particular, $\core(S_j)$ has nonempty interior and nonempty totally geodesic boundary. The group $\Delta_j$ is Zariski dense in $\SO^\circ(d,1)$ (\cite[Theorems~1.1 and~1.5]{MMO}, \cite[Lemma~4.8 and Proposition~4.9]{LO}). By Sullivan's theorem \cite[Theorem~7]{SulDensity},
\begin{equation}\label{eq:section-dimension}
  s_j:=\delta_{\Delta_j} =\delta_{\operatorname{Stab}_\Gamma(C_j)} =\dim_{\mathrm H}(\Lambda\cap C_j),
\end{equation}
where $\delta_\Delta$ denotes the critical exponent of a discrete group $\Delta$.

Similarly, $\delta=\dim_{\mathrm H}\Lambda$. By \cite[Section~12, in particular Lemma~12.3]{LO}, we have
$$
  n-2<\delta<n-1.
$$
In particular, $\Lambda$ is not contained in any proper round sphere in $\mathbb S^{n-1}$ and hence $\Gamma$ is Zariski dense in $G$ (see the proof of \cite[Proposition~4.9]{LO}).

We now identify the Hausdorff dimension of a typical slice of $\Lambda$.

\begin{lemma}\label{lem:typical}
For almost every oriented $d$-plane $P$ meeting the interior of $\hull(\Lambda)$,
$$
  \dim_{\mathrm H}(\Lambda\cap\partial_\infty P)=\delta-(n-d).
$$
\end{lemma}

\begin{proof}
Every oriented round $(d-1)$-sphere in $\mathbb S^{n-1}\subset\RR^n$ is of the form
$$
  \mathbb S^{n-1}\cap(a+L),
$$
where $L$ is an oriented $d$-dimensional linear subspace of $\RR^n$ and $a\in L^\perp$ with $|a|<1$. In these coordinates, the invariant measure on $G/H$ is equivalent to $dL\,da$, where $dL$ is the rotation-invariant probability measure on the oriented Grassmannian and $da$ is Lebesgue measure on $L^\perp$. Since $0<\mathcal H^\delta(\Lambda)<\infty$ \cite[Theorems~7 and~8]{SulDensity}, the slicing theorem of Marstrand and Mattila \cite[Theorems~7.7 and~10.10]{Mattila} gives
$$
  \dim_{\mathrm H}(\Lambda\cap(a+L))\leq\delta-(n-d)
$$
for almost every $(L,a)$, with equality on a set of positive measure.

A plane missing the interior of $\hull(\Lambda)$ either lies in a boundary hyperplane or is contained in a complementary open half-space. The former planes form a null set; in the latter case the ideal sphere meets $\Lambda$ in at most one point. Since $\delta-(n-d)>0$, equality therefore holds on a set of positive measure among the planes meeting the hull interior. The dimension of the slice is a $\Gamma$-invariant Borel function of the plane. Miller's ergodicity theorem \cite[Proposition~4.11]{Miller} now gives equality for almost every plane meeting the interior of the hull.
\end{proof}

\subsection*{Hopf coordinates and normalizations}
Let $a_t$ be dilation by $e^t$ in the upper half-space model and let $u_r$ be horizontal translation by $r\in\RR^{n-1}$. Write
$$
  A=\{a_t:t\in\RR\},\quad N=\{u_r:r\in\RR^{n-1}\},\quad U=N\cap H=\{u_r:r\in\RR^{d-1}\}.
$$
Right translation by $a_t$ is the frame flow. It contracts the $N$-orbits since $a_{-t}u_ra_t=u_{e^{-t}r}$.

For $g\in G$, set $g^+=g(\infty)$ and $g^-=g(0)$. We use the Busemann function
$$
  \beta_\xi(x,y)=\lim_{z\to\xi}\bigl(d(x,z)-d(y,z)\bigr).
$$
For $x,y,z\in\HH^n$, $\xi\in\partial_\infty\HH^n$ and $g\in G$,
\begin{equation}\label{eq:busemann}
  \beta_\xi(x,z)=\beta_\xi(x,y)+\beta_\xi(y,z),\quad \beta_{g\xi}(gx,gy)=\beta_\xi(x,y),\quad |\beta_\xi(x,y)|\leq d(x,y).
\end{equation}
We refer to the first identity as the \emph{cocycle identity}.

The Hopf coordinates on $G/M_0=\operatorname{T}^1 \HH^n$ are
$$
  (\xi,\eta,b)=(g^+,g^-,\beta_{g^-}(o,go)).
$$
Right translation by $a_t$ changes $b$ to $b-t$. On $H/M_H=\operatorname{T}^1 \HH^d$, we use the same coordinates with $\xi,\eta\in\partial_\infty\HH^d$.

Let $(\nu_z)_{z\in\HH^n}$ be a Patterson--Sullivan density of $\Gamma$ and $(\omega_z)_{z\in\HH^n}$ the visual probability density, so that $\omega_o$ is the $K$-invariant probability measure on $\partial_\infty\HH^n$. By definition,
$$
  \gamma_*\nu_z=\nu_{\gamma z},\qquad d\nu_z(\xi)=e^{\delta\beta_\xi(o,z)}\,d\nu_o(\xi) \qquad(\gamma\in\Gamma).
$$
The same relations hold for $(\omega_z)$ with $\Gamma$ replaced by $G$ and $\delta$ by $n-1$.

In Hopf coordinates, we define the Burger--Roblin and Bowen--Margulis--Sullivan measures on $\operatorname{T}^1\HH^n=G/M_0$ by
\begin{align*}
  d\widetilde m^{\BR}(gM_0) &=e^{\delta\beta_\xi(o,go)+(n-1)\beta_\eta(o,go)} \,d\nu_o(\xi)\,d\omega_o(\eta)\,db,\\
  d\widetilde m^{\BMS}(gM_0) &=e^{\delta(\beta_\xi(o,go)+\beta_\eta(o,go))} \,d\nu_o(\xi)\,d\nu_o(\eta)\,db.
\end{align*}
Both measures are $\Gamma$-invariant and hence descend to $\operatorname{T}^1 M$. We denote their lifts to $\GaG$ by $m^{\BR}$ and $m^{\BMS}$, respectively, using Haar probability on $M_0$; see \cite[Section~2]{MO} and \cite[Section~2.4]{Miller}.

For each $j$, we use the same formulas on $\operatorname{T}^1\HH^d$ with a Patterson--Sullivan density of $\Delta_j$ and the visual probability density of $\HH^d$, of exponents $s_j$ and $d-1$, respectively. The resulting measures descend to $\operatorname{T}^1 S_j$. We denote their lifts to $y_jH$ by $m_j^{\BR}$ and $m_j^{\BMS}$, respectively, using Haar probability on $M_H$.

We normalize each of the four measures to give mass one to $p^{-1}(\core(M))$, which on $y_jH$ consists precisely of the frames over $\core(S_j)$ by \eqref{eq:surface-core}.

The BMS measures are $A$-invariant. The supports of the ambient measures are
$$
  \supp m^{\BMS}=\{[g]\in\GaG:g^\pm\in\Lambda\},\qquad \supp m^{\BR}=\{[g]\in\GaG:g^+\in\Lambda\}.
$$
By \eqref{eq:surface-core}, $\supp m_j^{\BMS}$ is contained in $\supp m^{\BMS}$, which is a compact subset of $p^{-1}(\core(M))$. In particular, all the BMS measures are probability measures.

The BR measures on $\GaG$ and $y_jH$ are invariant under $N$ and $U$, respectively. Writing $(a_t)_*$ for pushforward by $x\mapsto xa_t$, we have
\begin{equation}\label{eq:scaling}
  (a_t)_*m^{\BR}=e^{(n-1-\delta)t}m^{\BR},\qquad (a_t)_*m_j^{\BR}=e^{(d-1-s_j)t}m_j^{\BR}.
\end{equation}

\subsection*{Projection to the base}
Throughout the paper, we take the Laplacian to be nonnegative, i.e., $\Delta=-\operatorname{div}\nabla$. On a convex cocompact hyperbolic manifold of dimension $k$ and critical exponent $s>(k-1)/2$, the bottom of the $L^2$ spectrum of the Laplacian is the simple isolated eigenvalue $s(k-1-s)$. The base eigenfunction is given by the total mass of the Patterson--Sullivan density, up to scaling \cite[Theorems~2.17 and~2.21]{Sullivan}. Since $\delta>n-2\geq(n-1)/2$, the base eigenfunction $\phi_0$ of $M$ exists. We normalize the Patterson--Sullivan density of $\Gamma$ so that
$$
  \phi_0(z)=\|\nu_z\|,\qquad \int_{\core(M)}\phi_0\,d\vol=1.
$$

Write $d\vol_j$ for hyperbolic volume on $S_j$ and set
$$
  \rho=\frac{d-1}{2},\qquad V_j=\vol_j(\core(S_j)),\qquad d\bar V_j=V_j^{-1}d\vol_j.
$$
When $s_j>\rho$, we normalize the Patterson--Sullivan density of $\Delta_j$ so that the base eigenfunction $\phi_j$ of $S_j$, regarded as a $K_H$-invariant function on $y_jH$, has unit norm in $L^2(m_j)$. We write $\mathsf{Av}(\phi_j)$ for its average over the core. Thus
$$
  \int_{S_j}\phi_j^2\,d\bar V_j=1,\qquad \mathsf{Av}(\phi_j)=\int_{\core(S_j)}\phi_j\,d\bar V_j.
$$

We also identify $\operatorname{T}^1\HH^n$ with $\HH^n\times\partial_\infty\HH^n$ by assigning to each unit tangent vector its basepoint $z$ and forward endpoint $\xi$.

\begin{lemma}\label{lem:br-coordinates}
In the coordinates $(z,\xi)$ on $\operatorname{T}^1\HH^n$,
$$
  d\widetilde m^{\BR}=c\,d\vol(z)\,d\nu_z(\xi)
$$
for a constant $c>0$. The same holds on $\operatorname{T}^1\HH^d$ for the BR measure of $S_j$, with the Patterson--Sullivan density of $\Delta_j$ in place of $(\nu_z)$.
\end{lemma}

\begin{proof}
Recall that the Hopf coordinates of $gM_0\in G/M_0\simeq\operatorname{T}^1\HH^n$ are $(\xi,\eta,b)=(g^+,g^-,\beta_{g^-}(o,go)).$ Fix $\xi\in\partial_\infty\HH^n$. For each $\eta\ne\xi$ and $b\in\RR$, let $z$ be the unique point on the geodesic from $\eta$ to $\xi$ satisfying $\beta_\eta(o,z)=b$. The map
$$
  (\partial_\infty\HH^n\smallsetminus\{\xi\})\times\RR \to\HH^n,\qquad (\eta,b)\mapsto z
$$
is a diffeomorphism, being the basepoint projection in Hopf coordinates with $\xi$ fixed. Hence we may write
$$
  e^{(n-1)\beta_\eta(o,z)}\,d\omega_o(\eta)\,db =J(z,\xi)\,d\vol(z)
$$
for a positive smooth function $J$. We claim that $J$ is constant. Indeed, for any $h\in G$, the Busemann cocycle identity and the conformality of the visual density give
$$
  \begin{aligned}
    &\beta_{h\eta}(o,hz) =\beta_\eta(o,z)-\beta_\eta(o,h^{-1}o),\\
    &d\omega_o(h\eta) =d\omega_{h^{-1}o}(\eta) =e^{(n-1)\beta_\eta(o,h^{-1}o)}\,d\omega_o(\eta).
  \end{aligned}
$$
Since $b$ changes by a translation for fixed $\eta$, the two exponential factors cancel, giving $J(hz,h\xi)=J(z,\xi).$ By transitivity of $G$ on $\operatorname{T}^1\HH^n$, we conclude that $J$ is a constant $c>0$.

Substituting into the Hopf formula for the BR measure gives
$$
  d\widetilde m^{\BR} =c\,e^{\delta\beta_\xi(o,z)}\,d\vol(z)\,d\nu_o(\xi) =c\,d\vol(z)\,d\nu_z(\xi).
$$
The same argument applies in dimension $d$.
\end{proof}

Our normalizations give
\begin{equation}\label{pro}
  p_*m=\frac{d\vol}{\vol(\core(M))},\qquad p_*m^{\BR}=\phi_0\,d\vol.
\end{equation}

For $s_j>\rho$, the projections of Haar and BR measures to $S_j$ are $d\bar V_j$ and $(\phi_j/\mathsf{Av}(\phi_j))d\bar V_j$, respectively. The factor $1/\mathsf{Av}(\phi_j)$ makes the latter have mass one on the core. For Haar probability $dk_H$ on $K_H$, write
$$
  (\sigma*dk_H)(f)=\int_{K_H}\int_{\GaG} f(xk)\,d\sigma(x)\,dk_H(k).
$$
Averaging over $K_H$ on each fiber of $y_jH\to S_j$ gives the first averaging identity of the introduction:
\begin{equation}\label{eq:surface-br}
  m_j^{\BR}*dk_H=\frac{\phi_j}{\mathsf{Av}(\phi_j)}\,m_j,\qquad p_*m_j^{\BR}=(\iota_j)_*\left(\frac{\phi_j}{\mathsf{Av}(\phi_j)}\,d\bar V_j\right).
\end{equation}

\subsection*{Mixing of the frame flow}
Let $w_0\in K_H$ reverse the first two vectors of the reference frame and fix the others. Then $w_0$ interchanges $0$ and $\infty$ and $w_0a_tw_0=a_{-t}$. Define the opposite BR measure by
$$
  m^{\BR_*}=(w_0)_*m^{\BR}.
$$

Since $\Gamma$ is Zariski dense and $m^{\BMS}$ is finite, the following theorem applies.

\begin{theorem}[Roblin--Winter {\cite[Theorem~3.4]{Roblin}, \cite[Theorems~1.4 and~6.3]{Winter}}]\label{th:winter}
For $f,g\in C_c(\GaG)$,
$$
  \lim_{t\to\infty}\int_{\GaG} f(xa_t)g(x)\,dm^{\BMS}(x) =m^{\BMS}(f)m^{\BMS}(g);
$$
\begin{equation}\label{eq:winter-spherical}
  \lim_{t\to\infty}e^{(n-1-\delta)t} \int_{\GaG} f(xa_t)g(x)\,dm(x) =C_W\,m^{\BR_*}(f)m^{\BR}(g),
\end{equation}
where $C_W>0$ depends only on the normalization of measures. Moreover,
\begin{equation}\label{eq:winter-br-bms}
  \lim_{t\to\infty}\int_{\GaG}f(xa_t)g(x)\,dm^{\BR}(x) =m^{\BMS}(f)m^{\BR}(g).
\end{equation}
\end{theorem}

Here we have used $\|m^{\BMS}\|=1$. Equation~\eqref{eq:winter-br-bms} extends to every $g\in L^1(m^{\BR})$ by approximation: replacing $g$ by $g_0$ changes the integral by at most $\|f\|_\infty\|g-g_0\|_{L^1(m^{\BR})}$, uniformly in $t$.

\section{Equidistribution of Haar measures}\label{sec:full-haar}

We strengthen Miller's equidistribution theorem \cite[Corollary~1.3]{Miller} by determining the limit of $m_j$ on all of $\GaG$.

\begin{theorem}\label{th:full-haar}
As $j\to\infty$,
$$
  m_j\to\mathbf1_{\Fstar}\,m.
$$
\end{theorem}

\begin{proof}
\emph{The limit on $\Fstar$.} Let $k_0\in K$ reverse the $d$-th and $(d+1)$-st vectors of the reference frame $F_0$ and fix all the others. Then $k_0$ preserves $\HH^d$ but reverses its orientation. Hence the stabilizer of the unoriented plane $\HH^d$ is $H'=H\sqcup Hk_0$.

With our convention that the first $d$ frame vectors are tangent to the plane, the measures of \cite[Section~3]{Miller} are the $H'$-invariant measures
$$
  \bar m_j=\tfrac12\bigl(m_j+(k_0)_*m_j\bigr) \quad\text{on }y_jH'.
$$
By \cite[(3.1)]{Miller}, the $\bar m_j$ are uniformly bounded on compact sets. Since $m_j\leq2\bar m_j$, the same holds for the $m_j$.

Passing to a subsequence, suppose that $m_j\to m_\infty$ in the \wstar\ topology. By \cite[Corollary~1.3]{Miller}, there exists $c>0$ such that
$$
  \tfrac12\bigl(m_\infty+(k_0)_*m_\infty\bigr) =c\,m\qquad\text{on }\Fstar.
$$
In particular, $m_\infty\ll m$ on $\Fstar$, and its density is $H$-invariant. By \cite[Proposition~4.11]{Miller}, $m|_{\Fstar}$ is ergodic even under the first factor $\SO^\circ(d,1)$ of $H$. Hence the density is constant almost everywhere. Since $k_0$ preserves both $\Fstar$ and $m$, the preceding identity gives
\begin{equation}\label{eq:one-orbit-haar}
  m_\infty|_{\Fstar}=c\,m|_{\Fstar}.
\end{equation}

As shown in the proof of \cite[Corollary~4.7]{Miller}, the limit of $\bar m_j$ along this subsequence gives zero mass to $p^{-1}(\partial\core(M))$. Since $m_j\leq2\bar m_j$, the same holds for $m_\infty$. By compactness of $p^{-1}(\core(M))$ and the inclusion $p^{-1}(M^*)\subset\Fstar$, we obtain
$$
  1=\lim_j m_j(p^{-1}(\core(M))) =m_\infty(p^{-1}(\core(M))) =c\,m(p^{-1}(M^*))=c.
$$

\smallskip\noindent\emph{Reflection across the boundary.}
Since $y_jH\subset\Fstar$, the measure $m_\infty$ is supported on $\overline{\Fstar}$. Since $c=1$, \eqref{eq:one-orbit-haar} shows that $m_\infty$ agrees with $m$ on $\Fstar$. It remains to show that
$$
  m_\infty(\partial\Fstar)=0.
$$
To this end, we compare the two sides of a collar of $\partial\core(M)$ by two different reflections.

Let $\mathsf d$ denote the signed distance to $\partial\core(M)$, positive outside $\core(M)$, and use the same notation for the corresponding function on $\HH^n$ and on $\GaG$. Fix $\varepsilon_0>0$ sufficiently small that the $\varepsilon_0$-neighborhoods of the components of $\partial\core(M)$ are pairwise disjoint embedded collars. Set
$$
  \mathcal U_\pm =\{x\in\GaG:0<\pm\mathsf d(x)<\varepsilon_0\}.
$$

For $g\in G$ with $|\mathsf d(go)|<\varepsilon_0$, let $B_g$ be the unique boundary hyperplane of $\hull(\Lambda)$ at distance less than $\varepsilon_0$ from $go$. Set
$$
  \mathcal C=\{[g]\in\GaG:|\mathsf d(go)|<\varepsilon_0, \ \tilde P_g\text{ crosses }B_g\}.
$$
Since a plane based in an outer collar meets the interior of $\hull(\Lambda)$ if and only if it crosses the corresponding boundary hyperplane, we have
\begin{equation}\label{cf}
  \mathcal U_+\cap\mathcal C=\mathcal U_+\cap\Fstar.
\end{equation}

We first reflect within the lifts of $S_j$. For $[g]\in y_jH\cap\mathcal C$, reflection in $\tilde P_g\cap B_g$ within $\tilde P_g$ preserves hyperbolic $d$-volume and reverses the sign of $\mathsf d$ in the collar of $B_g$. These reflections give a volume-preserving bijection between the following two subsets of $S_j=y_jH/K_H$:
$$
  (y_jH\cap\mathcal U_+\cap\mathcal C)/K_H \quad\text{and}\quad (y_jH\cap\mathcal U_-\cap\mathcal C)/K_H.
$$
This bijection is well defined, since changing the lift conjugates the corresponding reflections.

Since $y_jH\subset\Fstar$ and $m_j$ projects to $d\bar V_j$ on $S_j$, it follows from \eqref{cf} and the above reflection that
$$
  m_j(\mathcal U_+) =m_j(\mathcal U_+\cap\mathcal C) =m_j(\mathcal U_-\cap\mathcal C).
$$

We claim that $\partial(\mathcal U_-\cap\mathcal C)$ has zero $m_\infty$-mass. Indeed, we have already shown that $m_\infty(p^{-1}(\partial\core(M)))=0$. The remaining boundary lies in $\Fstar$ and is contained in the union of the level set $\{\mathsf d=-\varepsilon_0\}$ and the set of frames $[g]$ in $\mathcal U_-$ for which $\tilde P_g$ is asymptotic to $B_g$. Both sets have Haar measure zero, proving the claim.

Since $\mathcal U_+$ is open and $\mathcal U_-\cap\mathcal C$ is relatively compact, we obtain
$$
  \begin{aligned}
    &m_\infty(\mathcal U_+) \leq\liminf_{j\to\infty}m_j(\mathcal U_+) =\lim_{j\to\infty}m_j(\mathcal U_-\cap\mathcal C) =m(\mathcal U_-\cap\mathcal C).
  \end{aligned}
$$

We now reflect across $B_g$ in $\HH^n$. This reflection exchanges the two sides of the collar and preserves both hyperbolic volume and the spherical measure on the space of $d$-planes through each point. Hence, by \eqref{cf},
$$
  \begin{aligned}
    &m(\mathcal U_-\cap\mathcal C) =m(\mathcal U_+\cap\mathcal C) =m(\mathcal U_+\cap\Fstar) =m_\infty(\mathcal U_+\cap\Fstar).
  \end{aligned}
$$
Consequently,
$$
  m_\infty(\mathcal U_+\smallsetminus\Fstar)=0.
$$

Let $[g]\in\partial\Fstar$. If $\tilde P_g$ meets $\hull(\Lambda)$, it must lie in a boundary hyperplane, so $[g]\in p^{-1}(\partial\core(M))$. Otherwise, $\tilde P_g$ lies in a complementary open half-space of $\hull(\Lambda)$, bounded by a hyperplane $B$. Let $g_k\to g$ with $[g_k]\in\Fstar$. For all large $k$, the point $g_ko$ lies in the same half-space, while $\tilde P_{g_k}$ meets the interior of $\hull(\Lambda)$. Hence $\tilde P_{g_k}$ crosses $B$. Since $d\geq2$, its ideal boundary meets $\partial_\infty B$. Passing to the limit, so does $\partial_\infty\tilde P_g$, and hence $\tilde P_g$ is asymptotic to $B$. In particular, $[g]h\in\mathcal U_+\smallsetminus\Fstar$ for a nonempty open set of $h\in H$.

It follows that for any countable dense subset $H_0$ of $H$,
$$
  \partial\Fstar\subset p^{-1}(\partial\core(M))\cup \bigcup_{h\in H_0}(\mathcal U_+\smallsetminus\Fstar)h^{-1}.
$$
By the $H$-invariance of $m_\infty$, we conclude that $m_\infty(\partial\Fstar)=0$. Thus every subsequential limit is $\mathbf1_{\Fstar}\,m$, as desired.
\end{proof}

\begin{remark}\label{remarkb}
In dimension three, Theorem~\ref{th:full-haar} implies that
$$
  \lim_{j\to\infty} \frac{\ell(\partial\core(S_j))} {\operatorname{area}(\core(S_j))} =\frac{\pi}{4} \frac{\operatorname{area}(\partial\core(M))} {\operatorname{vol}(\core(M))}.
$$

Indeed, for $[g]\in\mathcal C$, let $\alpha$ denote the angle in $(0,\pi/2]$ at which $\tilde P_g$ crosses $B_g$, and set $\alpha=0$ outside $\mathcal C$. Along an outward normal to $\partial\core(S_j)$, the intrinsic distance $r$ from $\partial\core(S_j)$ satisfies $\sinh\mathsf d=\sin\alpha\sinh r$ by the hyperbolic sine law while $\mathsf d<\varepsilon_0$. Since the area element is $\cosh r\,dr\,d\ell$, for $0<\varepsilon<\varepsilon_0$, we obtain
$$
  \frac{\ell(\partial\core(S_j))} {\operatorname{area}(\core(S_j))} =\frac1{\sinh\varepsilon} \int_{\{0<\mathsf d<\varepsilon\}}\sin\alpha\,dm_j.
$$

By Theorem~\ref{th:full-haar}, we may replace $m_j$ by $m$ in the limit as $j\to\infty$, since the integrand is bounded, compactly supported and continuous outside an $m$-null set.

Let $d\sigma$ denote the hyperbolic area measure on $\partial\core(M)$ lifted by Haar probability on each fiber. In outward normal coordinates, the hyperbolic volume element is $\cosh^2t\,dt\,d\operatorname{area}$. Since $\alpha$ varies continuously at every transverse intersection, dominated convergence gives
$$
  \lim_{\varepsilon\to0}\frac1{\sinh\varepsilon} \int_{\{0<\mathsf d<\varepsilon\}}\sin\alpha\,dm =\frac1{\vol(\core(M))}\int\sin\alpha\,d\sigma.
$$
The assertion follows since $\cos\alpha$ is uniformly distributed on $[0,1]$ with respect to Haar probability on each fiber over $\partial\core(M)$, so that the average of $\sin\alpha$ is $\int_0^1\sqrt{1-v^2}\,dv=\frac{\pi}{4}.$
\end{remark}

\section{Spherical parameters and the lower bound for critical exponents}\label{sec:spherical}

Throughout this section, we assume only that
$$
  \delta-(n-d)>\rho=\frac{d-1}{2}.
$$
Combining Haar equidistribution with the Roblin--Winter mixing formula, we prove that
$$
  \liminf_{j\to\infty}s_j\geq \delta-(n-d).
$$
The key is to identify the largest real spherical parameter of the $H$-action on $L^2(m)$ and the corresponding eigenspace.

Let $dk$ and $dk_H$ denote Haar probability measures on $K$ and $K_H$, respectively. Since $p_*m=d\vol/\vol(\core(M))$ and $p_*m^{\BR}=\phi_0\,d\vol$, averaging over $K$ gives
$$
  m^{\BR}*dk=\vol(\core(M))\,\phi_0\,m.
$$
We show that averaging over the smaller group $K_H$ already gives an $L^2(m)$ density, which spans the eigenspace at the largest real spherical parameter (Proposition~\ref{lem:spec}).

\subsection*{Spherical functions and the Laplacian}

For $t\geq0$, let ${\mathsf T}_t$ denote the averaging operator over $K_Ha_tK_H$, defined for $f\in C_c(\GaG)$ or $f\in C_c(y_jH)$ by
$$
  {\mathsf T}_tf(x)=\int_{K_H}\int_{K_H} f(xk_1a_tk_2)\,dk_H(k_1)\,dk_H(k_2).
$$
In particular, for a $K_H$-invariant function $f$,
$$
  {\mathsf T}_tf(x)=\int_{K_H}f(xka_t)\,dk_H(k).
$$
As averages of unitary operators, the ${\mathsf T}_t$ are contractions on both $L^2(m)$ and $L^2(m_j)$, and are self-adjoint since $a_{-t}\in K_Ha_tK_H$.

The irreducible spherical unitary representations $(\pi_s,V_s)$ of $H$ are parametrized by
$$
  \Sigma=(\rho,d-1]\cup(\rho+i[0,\infty)).
$$
The parameters $\rho<s<d-1$ give the complementary series, $s=d-1$ the trivial representation, and $s=\rho+ir$, $r\geq0$, the spherical principal series; see \cite{Helgason} and \cite[Section~3.2]{MO}.

Let $v_s$ be a unit vector spanning $V_s^{K_H}$. The spherical function of parameter $s$ is given by
$$
  \varphi_s(b)=\langle\pi_s(b)v_s,v_s\rangle \qquad(b\in H).
$$
Viewed as a function on $H/K_H=\HH^d$, it is the unique radial eigenfunction of the Laplacian with eigenvalue $s(d-1-s)$ and value $1$ at $o$. We write $\varphi_s(t)=\varphi_s(a_t)$.

Since averaging over $K_H$ is the orthogonal projection onto $\CC v_s$, we have
\begin{equation}\label{eq:spherical-projection}
  \int_{K_H}\pi_s(ka_t)v_s\,dk_H(k) =\langle\pi_s(a_t)v_s,v_s\rangle v_s =\varphi_s(t)v_s.
\end{equation}

In the direct integral decomposition of $L^2(m)$ into irreducible $H$-representations, let $E(I)$ denote the orthogonal projection in $L^2(m)^{K_H}$ onto the part corresponding to the representations $\pi_s$ with $s$ in a Borel set $I\subset\Sigma$. By \eqref{eq:spherical-projection},
$$
  {\mathsf T}_t=\int_\Sigma\varphi_s(t)\,dE(s) \quad\text{on }L^2(m)^{K_H}.
$$
Thus for $f\in L^2(m)^{K_H}$, the measure $\mu_f(I)=\|E(I)f\|_2^2$ has total mass $\|f\|_2^2$ and satisfies
$$
  \langle{\mathsf T}_tf,f\rangle_m =\int_\Sigma\varphi_s(t)\,d\mu_f(s).
$$
We call $s\in\Sigma$ a \emph{spherical parameter} of the $H$-action on $L^2(m)$ if $s$ belongs to the support of $E$, that is, if $E(I)\ne0$ for every open neighborhood $I$ of $s$ in $\Sigma$.

The same spectral decomposition applies to $L^2(m_j)^{K_H}=L^2(S_j,d\bar V_j)$. Since the Laplacian on $S_j$ is the Casimir operator of $\SO^\circ(d,1)$ with the appropriate normalization, its spectral resolution is given by
$$
  \Delta_{S_j}=\int_\Sigma s(d-1-s)\,dE_j(s),
$$
where $E_j$ denotes the corresponding spherical spectral resolution. As $s\mapsto s(d-1-s)$ is injective on $\Sigma$, every $L^2$ eigenfunction $\phi$ of eigenvalue $s(d-1-s)$ satisfies
\begin{equation}\label{eq:surface-circle}
  {\mathsf T}_t\phi=\varphi_s(t)\phi.
\end{equation}

The main result of this section is the following.

\begin{proposition}\label{lem:spec}
The largest real spherical parameter of the $H$-action on $L^2(m)$ is $\delta-(n-d)$. Moreover,
$$
  m^{\BR}*dk_H=\phi_*\,m
$$
for some $\phi_*\in L^2(m)^{K_H}$ which is positive almost everywhere on $\Fstar$ and vanishes almost everywhere on its complement. The corresponding eigenspace is
$$
  \{f\in L^2(m)^{K_H}:{\mathsf T}_tf=\varphi_{\delta-(n-d)}(t)f \text{ for all }t>0\}=\CC\phi_*.
$$
\end{proposition}

We record two properties of spherical functions that will be used below.

\begin{proposition}\label{prop:spherical-functions}
\begin{enumerate}
\item[(1)] For every $t>0$, the function $s\mapsto\varphi_s(t)$ is strictly increasing on $[\rho,\infty)$.

\item[(2)] As $t\to\infty$, we have
\begin{equation}\label{eq:sph}
  \begin{aligned}
    &e^{(d-1-s)t}\varphi_s(t)\to{\mathsf c}_s>0 &&(\rho<s\leq d-1),\\
    &|\varphi_{\rho+ir}(t)|\leq\varphi_\rho(t) \ll(1+t)e^{-\rho t} &&(r\in\RR),
  \end{aligned}
\end{equation}
where ${\mathsf c}_s$ is Harish-Chandra's $c$-function.
\end{enumerate}
\end{proposition}

\begin{proof}
Recall that for every $s\in\CC$,
$$
  \varphi_s(t)=\int_{K_H}e^{s\beta_{k(\infty)}(o,a_to)}\,dk_H(k).
$$
Indeed, for each $\xi\in\partial_\infty\HH^d$, the function $z\mapsto e^{s\beta_\xi(o,z)}$ has Laplace eigenvalue $s(d-1-s)$, and the formula follows by uniqueness of the normalized radial eigenfunction.

Fix $t>0$. For distinct $s_1,s_2\in\RR$ and $0<\lambda<1$, H\"older's inequality gives
$$
  \varphi_{(1-\lambda)s_1+\lambda s_2}(t) <\varphi_{s_1}(t)^{1-\lambda}\varphi_{s_2}(t)^\lambda,
$$
where the inequality is strict since $k\mapsto\beta_{k(\infty)}(o,a_to)$ is nonconstant. Thus $s\mapsto\varphi_s(t)$ is strictly log-convex. Since $\varphi_s=\varphi_{d-1-s}$ by uniqueness of the normalized radial eigenfunction, this function is symmetric about $\rho$ and hence strictly increasing on $[\rho,\infty)$. This proves (1).

The inequality $|\varphi_{\rho+ir}(t)|\leq\varphi_\rho(t)$ follows directly from the integral formula. For the asymptotic estimates in (2), see \cite[Chapter~IV]{Helgason}.
\end{proof}

\begin{proof}[Proof of Proposition~\ref{lem:spec}]
For real $f,g\in C_c(\GaG)^{K_H}$, invariance of $m$ gives
$$
  \langle{\mathsf T}_tf,g\rangle_m =\int_{K_H}\int_{\GaG}f(xka_t)g(x)\,dm(x)\,dk_H(k) =\int_{\GaG}f(xa_t)g(x)\,dm(x).
$$
Since $w_0\in K_H$, we have
$$
  m^{\BR_*}(f)=m^{\BR}(f(\,\cdot\,w_0))=m^{\BR}(f).
$$
Thus \eqref{eq:winter-spherical} reads
\begin{equation}\label{eq:matrix}
  \lim_{t\to\infty}e^{(n-1-\delta)t}\langle{\mathsf T}_tf,g\rangle_m =C_W m^{\BR}(f)m^{\BR}(g).
\end{equation}
We compare this limit with the spectral decomposition of ${\mathsf T}_t$, noting that $n-1-\delta=d-1-(\delta-(n-d))$. Write ${\mathsf c}={\mathsf c}_{\delta-(n-d)}$.

We first show that $E((\delta-(n-d),d-1])=0$. Fix $s_0\in(\delta-(n-d),d-1]$. By the positivity of $\varphi_s(t)$ for real $s$ and Proposition~\ref{prop:spherical-functions},
$$
  \langle{\mathsf T}_tf,f\rangle_m \geq\varphi_{s_0}(t)\mu_f([s_0,d-1]) -\varphi_\rho(t)\|f\|_2^2.
$$
Since $s_0>\delta-(n-d)>\rho$, Proposition~\ref{prop:spherical-functions}(2) gives
$$
  \begin{aligned}
    &e^{(n-1-\delta)t}\varphi_{s_0}(t) \sim{\mathsf c}_{s_0}e^{(s_0-\delta+n-d)t}\to\infty,\\
    &e^{(n-1-\delta)t}\varphi_\rho(t) \ll(1+t)e^{-(\delta-(n-d)-\rho)t}\to0.
  \end{aligned}
$$
The finiteness of the limit in \eqref{eq:matrix} therefore forces $\mu_f([s_0,d-1])=0$. Letting $s_0\downarrow \delta-(n-d)$ and using density proves the claim.

Set $E_*=E(\{\delta-(n-d)\})$. For $s\in\supp E$, we have by Proposition~\ref{prop:spherical-functions}(2),
$$
  e^{(n-1-\delta)t}\varphi_s(t)\to
  \begin{cases}
    {\mathsf c}&\text{if }s=\delta-(n-d),\\
    0&\text{otherwise}.
  \end{cases}
$$
Moreover, by both parts of Proposition~\ref{prop:spherical-functions},
$$
  e^{(n-1-\delta)t}|\varphi_s(t)| \leq e^{(n-1-\delta)t}\varphi_{\delta-(n-d)}(t)\ll1.
$$
Thus, for every $f\in L^2(m)^{K_H}$, dominated convergence gives
$$
  \begin{aligned}
    &\|e^{(n-1-\delta)t}{\mathsf T}_tf-{\mathsf c}E_*f\|_2^2\\
    &\qquad=\int_\Sigma \left|e^{(n-1-\delta)t}\varphi_s(t) -{\mathsf c}\mathbf1_{\{\delta-(n-d)\}}(s)\right|^2 \,d\mu_f(s)\to0.
  \end{aligned}
$$
In particular, any $f$ satisfying ${\mathsf T}_tf=\varphi_{\delta-(n-d)}(t)f$ for all $t>0$ satisfies $E_*f=f$. The converse follows from the spectral decomposition.

Comparing with \eqref{eq:matrix}, we obtain, for real $f,g\in C_c(\GaG)^{K_H}$,
$$
  \langle E_*f,g\rangle_m =\frac{C_W}{{\mathsf c}}m^{\BR}(f)m^{\BR}(g).
$$
Choose a real $f_0\in C_c(\GaG)^{K_H}$ with $m^{\BR}(f_0)=1$. The preceding identity gives
$$
  \|E_*f_0\|_2^2=\frac{C_W}{{\mathsf c}}>0,\qquad E_*f=m^{\BR}(f)E_*f_0.
$$
By density, the range of $E_*$ is the line spanned by $E_*f_0$. In particular, $\delta-(n-d)$ is the largest real spherical parameter.

Set $\phi_*=({\mathsf c}/C_W)E_*f_0$. Then
$$
  \langle\phi_*,g\rangle_m=m^{\BR}(g) \qquad(g\in C_c(\GaG)^{K_H}\text{ real}).
$$
Applying this identity to the $K_H$-average of an arbitrary real test function gives
$$
  \phi_*\,m=m^{\BR}*dk_H.
$$
In particular, $\phi_*$ is nonnegative. Since $\Fstar$ is $H$-invariant,
$$
  {\mathsf T}_t(\mathbf1_{\Fstar}\phi_*) =\mathbf1_{\Fstar}{\mathsf T}_t\phi_* =\varphi_{\delta-(n-d)}(t)\mathbf1_{\Fstar}\phi_*.
$$
Hence $\mathbf1_{\Fstar}\phi_*$ is a multiple of $\phi_*$. This multiple is one, since $p^{-1}(M^*)\subset\Fstar$ and, by \eqref{pro},
$$
  \int_{p^{-1}(M^*)}\phi_*\,dm=m^{\BR}(p^{-1}(M^*))=1.
$$

It remains to show that $\phi_*$ is positive almost everywhere on $\Fstar$. Set $Z=\{x\in\Fstar:\phi_*(x)=0\}$. By $K_H$-invariance of $Z$ and the eigenfunction equation, for every $t\in\RR$,
$$
  \int_Z\phi_*(xa_t)\,dm(x) =\int_Z{\mathsf T}_{|t|}\phi_*\,dm =\varphi_{\delta-(n-d)}(|t|)\int_Z\phi_*\,dm=0.
$$
Nonnegativity of $\phi_*$ implies that $Z$ is $A$-invariant modulo null sets and hence $H$-invariant, since $H=K_HAK_H$. As $\phi_*$ does not vanish identically on $\Fstar$, the $H$-ergodicity of $m|_{\Fstar}$ \cite[Proposition~4.11]{Miller} gives $m(Z)=0$.
\end{proof}

\subsection*{The lower bound for the critical exponents}
\begin{corollary}\label{lem:lower}
If $\delta-(n-d)>\rho$, then
$$
  \liminf_{j\to\infty}s_j\geq\delta-(n-d).
$$
\end{corollary}

\begin{proof}
Fix $t>0$ and set $r_j=\max\{s_j,\rho\}$. By Sullivan's formula \cite[Theorem~2.17]{Sullivan}, the bottom of the spectrum of $S_j$ is $r_j(d-1-r_j)$. Thus every real spherical parameter occurring in $L^2(m_j)$ is at most $r_j$. By monotonicity for real parameters and the principal series bound in \eqref{eq:sph}, the spectral decomposition gives
$$
  \langle {\mathsf T}_tf,f\rangle_{m_j} \leq\varphi_{r_j}(t)\|f\|_{L^2(m_j)}^2 \qquad(f\in C_c(\Fstar)^{K_H}).
$$
Suppose that $s_j\to s$ along a subsequence. Since both $\bar f\,{\mathsf T}_tf$ and $|f|^2$ have compact support in $\Fstar$, Theorem~\ref{th:full-haar} gives
$$
  \langle {\mathsf T}_tf,f\rangle_m \leq\varphi_{\max\{s,\rho\}}(t)\|f\|_{L^2(m)}^2.
$$
By density this inequality holds for every $f\in L^2(\Fstar,m)^{K_H}$, extended by zero off $\Fstar$. Taking $f=\phi_*$ and using Proposition~\ref{lem:spec}, we obtain
$$
  \varphi_{\delta-(n-d)}(t)\leq\varphi_{\max\{s,\rho\}}(t).
$$
Since $\delta-(n-d)>\rho$, strict monotonicity gives $s\geq \delta-(n-d)$.
\end{proof}

\section{Arithmeticity and uniform estimates for base eigenfunctions}\label{sec:nonconcentration}

We now prove the estimates \eqref{one} and \eqref{two} for the base eigenfunctions. Let $\lambda_*$ be as in \eqref{ls} and set
$$
  \eta_d=\rho-\sqrt{\rho^2-\lambda_*}
  =\begin{cases}
    \rho(1-2\theta) & d=2,3,\\
    1 & d\geq4.
  \end{cases}
$$
Thus $\lambda_*=\eta_d(d-1-\eta_d)$.

In Sections~\ref{sec:nonconcentration}--\ref{sec:bms}, we assume, unless otherwise specified, that
$$
  n-1-\delta<\eta_d.
$$
For $d=2,3$, this is precisely the corresponding inequality in \eqref{eq:low-dim}, and for $d\geq4$ it holds automatically since $\delta>n-2$.

We fix $s_0$ such that
$$
  d-1-\eta_d<s_0<\delta-(n-d).
$$
By Corollary~\ref{lem:lower}, after discarding finitely many terms, we have $s_j\geq s_0$ for every $j$. Since $d-1-\eta_d\geq\rho$, the base eigenfunction $\phi_j$ exists and its eigenvalue satisfies
\begin{equation}\label{eq:surface-gap}
  \lambda_j:=s_j(d-1-s_j) \leq s_0(d-1-s_0)<\lambda_*.
\end{equation}
In proving the estimates below, we use only that $s_j\geq s_0>d-1-\eta_d$. This will allow us to apply them to subsequences in Section~\ref{sec:br}.

Recall from Section~\ref{sec:prelim} that
$$
  \int_{S_j}\phi_j^2\,d\bar V_j=1,\qquad \mathsf{Av}(\phi_j)=\int_{\core(S_j)}\phi_j\,d\bar V_j.
$$
In particular, $\mathsf{Av}(\phi_j)\leq1$ by Cauchy--Schwarz.

\begin{proposition}\label{prop:br-mean}
For some $p>2$, we have
$$
  \inf_j\mathsf{Av}(\phi_j)>0,\qquad \sup_j\|\phi_j\|_{L^p(m_j)}<\infty.
$$
\end{proposition}

We prove the second estimate first. Since $\phi_j$ is $K_H$-invariant, we have
$$
  \|\phi_j\|_{L^p(m_j)}^p=\int_{S_j}\phi_j^p\,d\bar V_j.
$$
We bound this integral by comparing Rayleigh quotients on $S_j$ and on a finite-volume congruence hyperbolic manifold $T_j$ covered by $S_j$. We then show that a fixed proportion of the $L^2$ mass of $\phi_j$ lies in the core, which gives the first estimate by H\"older's inequality.

\subsection*{The comparison manifolds}

The existence of the comparison manifolds rests on the following arithmeticity theorem.

\begin{theorem}[Miller {\cite[Theorem~1.1 and its proof]{Miller}}]\label{th:arithmeticity}
If $M$ contains infinitely many distinct maximal properly immersed totally geodesic submanifolds of dimension at least two meeting the interior of its convex core, then $\Gamma$ is contained in an arithmetic lattice of simplest type in $G$.
\end{theorem}

Recall that an arithmetic lattice in $\SO^\circ(k,1)$ is of \emph{simplest type} if, up to conjugation, it is commensurable with
$$
  \SO(Q,\mathcal O_F)\cap\SO(Q,\RR)^\circ,
$$
where $F$ is a totally real number field and $Q$ is a quadratic form over $F$ of signature $(k,1)$ at one real place and positive definite at all others.

We call a lattice \emph{congruence} if it contains the projection of a principal congruence subgroup of a semisimple group over a number field to its unique noncompact archimedean factor.

In dimension three, Benoist--Oh \cite[Theorem~1.3 and its proof]{BO} proved that if $M$ covers a finite-volume arithmetic manifold, then every closed geodesic plane meeting $M^*$ projects to a closed plane of finite area in that manifold. We need the following version in arbitrary dimension, together with a congruence condition and a uniform volume bound.

\begin{lemma}\label{lem:arithmetic}
After passing to a fixed finite cover of $M$ and replacing each $S_j$ by a connected lift, there are coverings $\sigma_j:S_j\to T_j$ onto finite-volume congruence hyperbolic $d$-manifolds of simplest type such that
$$
  V_j=\vol_j(\core(S_j))\leq C_0\,\vol(T_j)
$$
with $C_0$ independent of $j$.
\end{lemma}

\begin{proof}
By Theorem~\ref{th:arithmeticity}, we may identify $G$ with $\SO(Q,\RR)^\circ$ so that $\Gamma$ is contained in a lattice commensurable with $\SO(Q,\mathcal O_F)\cap G$, where $F$ and $Q$ are as above with $k=n$. Choose a torsion-free principal congruence subgroup $\Gamma_0$ of $\SO(Q,\mathcal O_F)\cap G$. Replacing $\Gamma$ by $\Gamma\cap\Gamma_0$ and each $S_j$ by a connected lift, we may assume that $\Gamma<\Gamma_0$.

Consider the covering
$$
  p_0:M\to\Gamma_0\backslash\HH^n
$$
and set
$$
  \widehat\Delta_{0,j}=g_j^{-1}\Gamma_0g_j\cap H,\qquad \Delta_{0,j}=\operatorname{pr}_1(\widehat\Delta_{0,j}).
$$
As before, $\Delta_{0,j}$ is discrete and the projection is injective on $\widehat\Delta_{0,j}$. The inclusion $\Delta_j<\Delta_{0,j}$ induces a covering
$$
  \sigma_j:S_j\to T_j:=\Delta_{0,j}\backslash\HH^d.
$$

Let $\mathbf L_j$ be the identity component of the Zariski closure of $g_j\widehat\Delta_jg_j^{-1}$. Since $g_j\widehat\Delta_jg_j^{-1}$ consists of $F$-rational points, $\mathbf L_j$ is defined over $F$. By Zariski density of $\Delta_j$ in $\SO^\circ(d,1)$, we have
$$
  g_j^{-1}\mathbf L_j(\RR)^\circ g_j =\SO^\circ(d,1)\times K_j'
$$
for some compact subgroup $K_j'<\SO(n-d)$. Indeed, the first projection is surjective, and $\SO^\circ(d,1)$ has no nontrivial continuous homomorphism into a compact Lie group.

In particular, $\mathbf L_j$ is reductive with compact center and hence has no nontrivial $F$-characters. Since $\mathbf L_j$ is compact at all other real places, the Borel--Harish-Chandra theorem \cite{BHC} implies that $\Gamma_0\cap\mathbf L_j(\RR)^\circ$ is a lattice. After conjugation by $g_j^{-1}$, its projection onto $\SO^\circ(d,1)$ is a lattice contained in $\Delta_{0,j}$. It is congruence, since it contains the projection of the principal congruence subgroup of the same level as $\Gamma_0$ in the semisimple group $[\mathbf L_j,\mathbf L_j]$.

Since $\Delta_{0,j}$ is discrete, this inclusion has finite index. Hence $T_j$ is a finite-volume congruence hyperbolic manifold. For $d=2$, it is of simplest type, as is every arithmetic hyperbolic surface. For $d\geq3$, note that $\partial\core(S_j)$ is nonempty and each of its components projects under $\sigma_j$ to a compact immersed totally geodesic hypersurface in $T_j$. It follows that $T_j$ is of simplest type \cite[Remark~2.2]{FLMS}.

Finally, by compactness of $\core(M)$, the covering $p_0$ has uniformly bounded multiplicity on $\core(M)$, say by $C_0$. Moreover, $\iota_j$ is injective on each fiber of $\sigma_j$, since the induced map of fibers
$$
  \widehat\Delta_j\backslash\widehat\Delta_{0,j} \to\Gamma\backslash\Gamma_0,\qquad [\gamma]\mapsto[g_j\gamma g_j^{-1}]
$$
is injective by the definition of $\widehat\Delta_j$. Since $\core(S_j)=\iota_j^{-1}(\core(M))$, we obtain
\[
  V_j=\int_{T_j}\#\bigl(\sigma_j^{-1}(y)\cap\core(S_j)\bigr) \,d\vol_{T_j}(y) \leq C_0\,\vol(T_j).\qedhere
\]
\end{proof}

Under a finite covering of $S_j$, the core lifts to the core. Hence $\phi_j$ lifts with the same normalization, and all its moments with respect to $d\bar V_j$ are unchanged. We may therefore work on the covers of Lemma~\ref{lem:arithmetic}, retaining the same notation.

\subsection*{The spectral bound}

Let $T$ be a connected finite-volume congruence hyperbolic $d$-manifold of simplest type. We claim that the nonzero spectrum of the Laplacian on $T$ is bounded below by $\lambda_*=\eta_d(d-1-\eta_d)$. Equivalently,
\begin{equation}\label{eq:ramanujan-bound}
  \lambda_*\left(\int_T v^2\,d\vol_T- \frac{1}{\vol(T)}\left(\int_T v\,d\vol_T\right)^2\right) \leq\int_T|\nabla v|^2\,d\vol_T
\end{equation}
for every $v\in W^{1,2}(T)$, the Sobolev space of real-valued functions satisfying $\int_T(|v|^2+|\nabla v|^2)\,d\vol_T<\infty,$ where $\nabla v$ denotes the weak gradient.

It suffices to prove \eqref{eq:ramanujan-bound} on the finite cover corresponding to the projected principal congruence subgroup, since lifting $v$ multiplies both sides by the degree of the cover.

For $d\geq4$, Bergeron--Clozel \cite[Theorem~1.2]{BC} show that the spectrum below $\rho^2-1/4$ is contained in
$$
  \{k(d-1-k):k\in\mathbb Z,\ 0\leq k<\rho\}.
$$
The desired bound follows since the smallest positive number in this set is $d-2=\lambda_*$ and
$$
  \rho^2-\tfrac14-(d-2)=\frac{(d-2)(d-4)}4\geq0.
$$

For $d=2,3$, we assume the archimedean part of Hypothesis $H_2(\theta)$ of Blomer--Brumley \cite{BB}: for every cuspidal automorphic representation of $\mathrm{GL}_2$ over a number field with unitary central character, the real parts of its Langlands exponents at every archimedean place lie in $[-\theta,\theta]$.

Since the continuous spectrum, if present, starts at $\rho^2$, it suffices to consider an eigenvalue $\rho^2-r^2$ with $0<r<\rho$. By the quaternionic description of arithmetic lattices in dimensions two and three and the Jacquet--Langlands correspondence, such an eigenvalue gives rise to a cuspidal automorphic representation of $\mathrm{GL}_2$ with unitary central character. At the archimedean place corresponding to $\HH^d$, the real parts of its Langlands exponents are $\pm r$ for $d=2$ and $\pm r/2$ for $d=3$, the factor of two coming from the normalization $|z|_{\CC}=|z|^2$. Hence
$$
  r\leq 2\rho\theta=\rho-\eta_d
$$
and therefore
$$
  \rho^2-r^2\geq\rho^2-(\rho-\eta_d)^2=\lambda_*.
$$
This proves \eqref{eq:ramanujan-bound} in all dimensions.

\subsection*{A comparison of integrals}

We now use the spectral bound on $T_j$ to estimate integrals on $S_j$. In this subsection, all $L^2$ norms are taken with respect to hyperbolic volume.

For $w\in W^{1,2}(S_j)$, set
$$
  v(y)=\left(\sum_{\sigma_j x=y}|w(x)|^2\right)^{1/2} \qquad\text{for almost every }y\in T_j.
$$
Then $v\in W^{1,2}(T_j)$ and
$$
  \|v\|_2^2=\|w\|_2^2,\qquad \|\nabla v\|_2^2\leq\|\nabla w\|_2^2.
$$
The first identity follows by integration over the fibers. For the inequality, suppose first that $w\in C_c^\infty(S_j)$. On a sufficiently small open ball $B\subset T_j$, let $\tau_i:B\to S_j$ be the inverse branches of $\sigma_j$ and set $w_i=w\circ\tau_i$. Locally, only finitely many of the $w_i$ are nonzero, so $v$ is locally Lipschitz. On $\{v>0\}$, Cauchy--Schwarz gives
$$
  |\nabla v|^2 =\frac{|\sum_i w_i\nabla w_i|^2}{\sum_i w_i^2} \leq\sum_i|\nabla w_i|^2.
$$
Since $\nabla v$ vanishes almost everywhere on $\{v=0\}$, integration gives the desired inequality. The general case follows by approximation, since $w\mapsto v$ is a contraction in $L^2$ and the $L^2$ norm of the gradient is lower semicontinuous under $L^2$ convergence.

Applying \eqref{eq:ramanujan-bound} to $v$, we obtain
\begin{equation}\label{eq:cover-estimate}
  \|w\|_2^2-\frac1{\lambda_*}\|\nabla w\|_2^2 \leq\frac1{\vol(T_j)} \left(\int_{T_j}v\,d\vol_{T_j}\right)^2.
\end{equation}

\begin{proof}[Proof of Proposition~\ref{prop:br-mean}]
\emph{The $L^p$ bound.} Since $p^2/(4(p-1))\to1$ as $p\to2$, \eqref{eq:surface-gap} allows us to choose $2<p<4$ such that
$$
  b:=\frac{p^2}{4(p-1)}s_0(d-1-s_0)<\lambda_*.
$$
For each $j$, convex cocompactness of $S_j$ gives a positive lower bound for its injectivity radius. The Harnack inequality and square integrability therefore imply that $\phi_j$ is bounded. Hence $\phi_j^{p/2},\phi_j^{p-1}\in W^{1,2}(S_j)$.

Taking the $L^2$ inner product of $\Delta\phi_j=\lambda_j\phi_j$ with $\phi_j^{p-1}$ and integrating by parts, we obtain
$$
  (p-1)\int_{S_j}\phi_j^{p-2}|\nabla\phi_j|^2\,d\vol_j =\lambda_j\int_{S_j}\phi_j^p\,d\vol_j.
$$
Here integration by parts is justified by the density of $C_c^\infty(S_j)$ in $W^{1,2}(S_j)$, since $S_j$ is complete. By the chain rule,
$$
  \begin{aligned}
    &\|\nabla(\phi_j^{p/2})\|_2^2 =\frac{p^2}{4}\int_{S_j} \phi_j^{p-2}|\nabla\phi_j|^2\,d\vol_j=\frac{p^2\lambda_j}{4(p-1)} \|\phi_j^{p/2}\|_2^2 \leq b\|\phi_j^{p/2}\|_2^2.
  \end{aligned}
$$
Applying \eqref{eq:cover-estimate} to $w=\phi_j^{p/2}$, we obtain
$$
  \left(1-\frac b{\lambda_*}\right) \int_{S_j}\phi_j^p\,d\vol_j \leq\frac1{\vol(T_j)} \left(\int_{T_j}v_j\,d\vol_{T_j}\right)^2,
$$
where $v_j$ is the function on $T_j$ associated to $\phi_j^{p/2}$.

Since $p>2$, comparison of the $\ell^p$ and $\ell^2$ norms on each fiber gives
$$
  v_j(y)=\left(\sum_{\sigma_j x=y}\phi_j(x)^p\right)^{1/2} \leq\left(\sum_{\sigma_j x=y}\phi_j(x)^2\right)^{p/4}.
$$
Since $p<4$, H\"older's inequality with exponents $4/p$ and $4/(4-p)$ gives
$$
  \begin{aligned}
    &\int_{T_j}v_j\,d\vol_{T_j} \leq\int_{T_j} \left(\sum_{\sigma_j x=y}\phi_j(x)^2\right)^{p/4} \,d\vol_{T_j}(y)\\
    &\qquad\leq\vol(T_j)^{1-p/4} \left(\int_{S_j}\phi_j^2\,d\vol_j\right)^{p/4} =\vol(T_j)^{1-p/4}V_j^{p/4}.
  \end{aligned}
$$
Consequently, by Lemma~\ref{lem:arithmetic},
$$
  \int_{S_j}\phi_j^p\,d\bar V_j \leq\frac1{1-b/\lambda_*} \left(\frac{V_j}{\vol(T_j)}\right)^{p/2-1} \leq\frac{C_0^{p/2-1}}{1-b/\lambda_*}.
$$
This proves \eqref{two}.

\smallskip\noindent\emph{The $L^2$ mass on the core.}
Set $D_j=\core(S_j)$. We next show that
$$
  \lambda_*\int_{S_j\smallsetminus D_j}\phi_j^2\,d\bar V_j \leq\int_{S_j\smallsetminus D_j}|\nabla\phi_j|^2\,d\bar V_j.
$$
In normal coordinates $(z,r)\in\partial D_j\times(0,\infty)$ on $S_j\smallsetminus D_j$, the hyperbolic volume element is
$$
  d\vol_j=J(r)\,dr\,d\vol_{\partial D_j}(z),\qquad J(r)=(\cosh r)^{d-1}.
$$
Set $a=d-1-\eta_d$. Since $\eta_d\leq1$, we have $\lambda_*=a\eta_d\leq a$. For any real-valued $u\in C_c^\infty([0,\infty))$, completing the square gives
$$
  \begin{aligned}
    \int_0^\infty |u'|^2J\,dr &=\int_0^\infty |u'+a\tanh r\,u|^2J\,dr+\int_0^\infty \left(\lambda_*+\frac{a-\lambda_*}{\cosh^2 r}\right) u^2J\,dr\\
    & \geq\lambda_*\int_0^\infty u^2J\,dr.
  \end{aligned}
$$
Indeed, $J'/J=(d-1)\tanh r$, and the boundary term at $r=0$ vanishes since $\tanh 0=0$.

We apply this inequality to $u(r)=\phi_j(z,r)$, first cutting off at large $r$, and integrate over $\partial D_j$. Since $\phi_j\in W^{1,2}(S_j)$, we may let the cutoff tend to one. The desired inequality follows from $|\partial_r\phi_j|\leq|\nabla\phi_j|$.

By our normalization,
$$
  \int_{S_j}\phi_j^2\,d\bar V_j=1,\qquad \int_{S_j}|\nabla\phi_j|^2\,d\bar V_j=\lambda_j.
$$
Hence, by \eqref{eq:surface-gap},
\begin{equation}\label{eq:core-mass}
  \int_{D_j}\phi_j^2\,d\bar V_j \geq 1-\frac{\lambda_j}{\lambda_*} \geq 1-\frac{s_0(d-1-s_0)}{\lambda_*}>0.
\end{equation}

\smallskip\noindent\emph{The average over the core.}
Applying H\"older's inequality to
$$
  \phi_j^2=\phi_j^{(p-2)/(p-1)}(\phi_j^p)^{1/(p-1)},
$$
we obtain
$$
  \int_{D_j}\phi_j^2\,d\bar V_j \leq\mathsf{Av}(\phi_j)^{(p-2)/(p-1)} \left(\int_{D_j}\phi_j^p\,d\bar V_j\right)^{1/(p-1)}.
$$
Combining \eqref{eq:core-mass} with the uniform $L^p$ bound proved above, we conclude that
$$
  1\ll\mathsf{Av}(\phi_j)^{(p-2)/(p-1)}.
$$
Since $p>2$, this proves \eqref{one}.
\end{proof}

\begin{corollary}
For the congruence manifolds $T_j$ of Lemma~\ref{lem:arithmetic}, we have
$$
  \vol(T_j)\asymp\vol_j(\core(S_j)).
$$
\end{corollary}

\begin{proof}
In the proof of Proposition~\ref{prop:br-mean}, we obtained, for some $p>2$,
$$
  \int_{S_j}\phi_j^p\,d\bar V_j \ll\left(\frac{V_j}{\vol(T_j)}\right)^{p/2-1}.
$$
On the other hand, by H\"older's inequality and \eqref{eq:core-mass},
$$
  \int_{S_j}\phi_j^p\,d\bar V_j \geq\left(\int_{\core(S_j)}\phi_j^2\,d\bar V_j\right)^{p/2} \gg1.
$$
Hence $\vol(T_j)\ll V_j$, and the reverse inequality follows from Lemma~\ref{lem:arithmetic}.
\end{proof}

\begin{remark}[Spherical matrix coefficients]
The hypothesis $n-1-\delta<\eta_d$ can be interpreted in terms of spherical matrix coefficients. For a unitary representation $\pi$ of $H$ on a Hilbert space $V$ with $V^{K_H}\ne\{0\}$, we have
$$
  \|\mathsf T_t\|_{V^{K_H}} =\sup_{\substack{f,g\in V^{K_H}, \|f\|=\|g\|=1}} |\langle\pi(a_t)f,g\rangle|,
$$
since averaging over $K_H$ is the orthogonal projection onto $V^{K_H}$.

Let $x_jH$ be the image of $y_jH$ in $\Gamma_0\backslash G$, so that $L^2(x_jH)^{K_H}=L^2(T_j)$, and let $L^2_0$ denote the orthogonal complement of the constants. By \eqref{eq:ramanujan-bound} and Proposition~\ref{prop:spherical-functions},
$$
  \sup_j\|\mathsf T_t\|_{L^2_0(x_jH)^{K_H}} \ll(1+t)e^{-\eta_dt},
$$
whereas by Proposition~\ref{lem:spec},
$$
  \|\mathsf T_t\|_{L^2(\GaG)^{K_H}} =\varphi_{\delta-(n-d)}(t)\asymp e^{-(n-1-\delta)t} \qquad(t\geq1).
$$
Thus the hypothesis says that, off the constants, the spherical matrix coefficients on the finite-volume orbits $x_jH$ decay uniformly at a faster exponential rate than the optimal rate on $\GaG$.
\end{remark}

\section{Equidistribution of Burger--Roblin measures}\label{sec:br}
We first prove equidistribution of the $K_H$-averages of $m_j^{\BR}$. Here we use the lower bounds for $\mathsf{Av}(\phi_j)$ and $\liminf_j s_j$ from Proposition~\ref{prop:br-mean} and Corollary~\ref{lem:lower}, respectively.

\begin{theorem}[Equidistribution of the $K_H$-averages]\label{th:rotated}
We have
$$
  \mu_j:=m_j^{\BR}*dk_H =\frac{\phi_j}{\mathsf{Av}(\phi_j)}\,m_j \to m^{\BR}*dk_H.
$$
Moreover, $s_j\to\delta-(n-d)$.
\end{theorem}

\begin{proof}
\emph{Existence of an $L^2$ density.} By Proposition~\ref{prop:br-mean}, $c:=\inf_j\mathsf{Av}(\phi_j)>0$. Since $\|\phi_j\|_{L^2(m_j)}=1$, the identity \eqref{eq:surface-br} and Cauchy--Schwarz give, for $f\in C_c(\GaG)$,
\begin{equation}\label{eq:cs}
  |\mu_j(f)|^2 =\frac{|m_j(\phi_j f)|^2}{\mathsf{Av}(\phi_j)^2} \leq\frac{1}{c^2}m_j(|f|^2).
\end{equation}
By Theorem~\ref{th:full-haar}, the right-hand side converges to $c^{-2}\int_{\Fstar}|f|^2\,dm$. In particular, the $\mu_j$ are uniformly bounded on compact sets. The same holds for the $m_j^{\BR}$, since for every compact $B\subset\GaG$,
$$
  m_j^{\BR}(B)\leq m_j^{\BR}(BK_H)=\mu_j(BK_H).
$$

Passing to a subsequence, suppose that $m_j^{\BR}\to\nu$ in the \wstar\ topology and $s_j\to s$. Since $K_H$ is compact, $\mu_j\to\mu:=\nu*dk_H$ along the same subsequence. By \eqref{eq:cs},
$$
  |\mu(f)|\leq c^{-1}\|f\|_{L^2(m)}.
$$
Thus $\mu$ extends to a bounded linear functional on $L^2(m)$. By the Riesz representation theorem and the $K_H$-invariance of $\mu$, we may write
$$
  \mu=\nu*dk_H=\phi_\infty\,m,\qquad 0\leq\phi_\infty\in L^2(m)^{K_H}.
$$
Our aim is to show that $\phi_\infty=\phi_*$, where $\phi_*\,m=m^{\BR}*dk_H$ by Proposition~\ref{lem:spec}.

Since $\mu\ll m$, the boundary of the compact set $p^{-1}(\core(M))$ has $\mu$-measure zero. Hence
\begin{equation}\label{eq:rotated-mass}
  \int_{p^{-1}(\core(M))}\phi_\infty\,dm =\lim_j\mu_j(p^{-1}(\core(M)))=1.
\end{equation}

\smallskip\noindent\emph{Proof that $\phi_\infty=\phi_*$.}
Fix $t>0$. For $f\in C_c(\GaG)^{K_H}$, self-adjointness of ${\mathsf T}_t$ on $L^2(m_j)$ and \eqref{eq:surface-circle} give
\begin{equation}\label{eq:rotated-circle}
  \begin{aligned}
    \mu_j({\mathsf T}_tf) &=\frac{1}{\mathsf{Av}(\phi_j)}\int_{y_jH}\phi_j\,{\mathsf T}_tf\,dm_j\\
    &=\frac{1}{\mathsf{Av}(\phi_j)}\int_{y_jH}({\mathsf T}_t\phi_j)f\,dm_j =\varphi_{s_j}(t)\mu_j(f).
  \end{aligned}
\end{equation}
Since ${\mathsf T}_tf$ is continuous and compactly supported, letting $j\to\infty$ and using self-adjointness on $L^2(m)$, we obtain
$$
  \langle f,{\mathsf T}_t\phi_\infty\rangle_m =\mu({\mathsf T}_tf) =\varphi_s(t)\langle f,\phi_\infty\rangle_m.
$$
Both ${\mathsf T}_t\phi_\infty$ and $\phi_\infty$ are $K_H$-invariant, and hence
$$
  {\mathsf T}_t\phi_\infty=\varphi_s(t)\phi_\infty \qquad(t>0).
$$
By Corollary~\ref{lem:lower}, $s\geq \delta-(n-d)$. On the other hand, $\phi_\infty\ne0$ by \eqref{eq:rotated-mass}, so Proposition~\ref{lem:spec} and the principal series bound in \eqref{eq:sph} give
$$
  \varphi_s(t)\leq\|{\mathsf T}_t\|_{L^2(m)^{K_H}} \leq\varphi_{\delta-(n-d)}(t).
$$
By strict monotonicity, $s\leq \delta-(n-d)$. Thus $s=\delta-(n-d)$.

Proposition~\ref{lem:spec} now gives $\phi_\infty=C\phi_*$. Both densities integrate to one over $p^{-1}(\core(M))$ by \eqref{eq:rotated-mass} and the normalization of $m^{\BR}$. Hence $C=1$ and
$$
  \phi_\infty=\phi_*,\qquad \nu*dk_H=m^{\BR}*dk_H.
$$
Thus every subsequence has a further subsequence along which $\mu_j\to m^{\BR}*dk_H$ and $s_j\to \delta-(n-d)$.
\end{proof}
\subsection*{Removing the $K_H$-average}

To recover $\nu$ from its $K_H$-average, we use its invariance under $M_H$ and $U$ and its scaling under $A$. We first work on $H$, where the key observation is that for any fixed $s>0$, a finite measure $\sigma$ on $\partial_\infty\HH^d$ is uniquely determined by its Poisson integral
$$
  z\mapsto\int_{\partial_\infty\HH^d} e^{s\beta_\xi(o,z)}\,d\sigma(\xi) \qquad(z\in\HH^d).
$$
\begin{lemma}\label{lem:poisson-H}
Let $\sigma$ be a nonzero Radon measure on $H$ invariant under right translation by $M_H$ and $U$. Suppose that for some $s\geq\rho$,
$$
  (a_t)_*\sigma=e^{(d-1-s)t}\sigma\qquad(t\in\RR).
$$
Then the projection of $\sigma$ to $H/K_H=\HH^d$ uniquely determines both $\sigma$ and $s$.
\end{lemma}

\begin{proof}
In the coordinates $ka_tu_r\in H=K_HAU$, where $k\in K_H$, $t\in\RR$ and $r\in\RR^{d-1}$, right translation by $u_v$ adds $v$ to $r$, while right translation by $a_b$ sends
$$
  (k,t,r)\mapsto(k,t+b,e^{-b}r).
$$
By $U$-invariance, $d\sigma=d\lambda(k,t)\,dr$ for some Radon measure $\lambda$ on $K_H\times\RR$. Since the pushforward of $dr$ under $r\mapsto e^{-b}r$ is $e^{(d-1)b}dr$, the scaling property of $\sigma$ implies that $e^{-st}d\lambda(k,t)$ is translation invariant in $t$. Hence
\begin{equation}\label{eq:local-br}
  d\sigma=d\widehat\eta(k)\,e^{st}\,dt\,dr
\end{equation}
for some finite measure $\widehat\eta$ on $K_H$. Since $M_H$ centralizes $A$ and acts orthogonally on $U$, $\widehat\eta$ is right $M_H$-invariant. It is therefore determined by its projection $\eta$ to $K_H/M_H=\partial_\infty\HH^d$ under $k\mapsto k(\infty)$.

For fixed $k$, set $\xi=k(\infty)$ and $z=ka_tu_ro$. Since $a_tu_ro=(e^tr,e^t)$ in the upper half-space model, we have
$$
  d\vol(z)=dt\,dr,\qquad \beta_\xi(o,z)=t.
$$
Thus, in the coordinates $(z,\xi)$ on $H/M_H=\operatorname{T}^1\HH^d$, the projection of \eqref{eq:local-br} is
\begin{equation}\label{eq:plane-br}
  e^{s\beta_\xi(o,z)}\,d\vol(z)\,d\eta(\xi).
\end{equation}
In particular, the projection of $\sigma$ to $\HH^d$ has smooth density given by the Poisson integral
$$
  F(z)=\int_{\partial_\infty\HH^d} e^{s\beta_\xi(o,z)}\,d\eta(\xi).
$$

Since $F>0$ and $\Delta F=s(d-1-s)F$, the function $F$ determines $s(d-1-s)$ and hence $s$, as $s\mapsto s(d-1-s)$ is injective on $[\rho,\infty)$. This is where we use the assumption $s\geq\rho$.

It remains to show that, for any fixed $s>0$, the Poisson integral $F$ determines $\eta$. In the unit ball model centered at $o$, set $w=2z/(1+|z|^2)$. Since
$$
  e^{\beta_\xi(o,z)}=\frac{1-|z|^2}{|z-\xi|^2},
$$
we have
$$
  \left(\frac{1+|z|^2}{1-|z|^2}\right)^s F(z) =\int_{\mathbb S^{d-1}}(1-\langle w,\xi\rangle)^{-s} \,d\eta(\xi).
$$
For $v\in\RR^d$ and $k\geq1$, the $k$-th derivative at zero along $w=tv$ of the right-hand side is
$$
  s(s+1)\cdots(s+k-1) \int_{\mathbb S^{d-1}}\langle v,\xi\rangle^k\,d\eta(\xi).
$$
Since the coefficient is nonzero, varying $v$ determines all moments of degree $k$. Together with $F(o)$, they determine $\eta$ by the density of polynomials in $C(\mathbb S^{d-1})$. Hence $\sigma$ is determined by \eqref{eq:local-br}.
\end{proof}

\begin{corollary}\label{lem:poisson}
Let $\sigma$ be a nonzero Radon measure on $\GaG$ invariant under right translation by $M_H$ and $U$. Suppose that for some $s\geq\rho$,
$$
  (a_t)_*\sigma=e^{(d-1-s)t}\sigma\qquad(t\in\RR).
$$
Then $\sigma*dk_H$ uniquely determines both $\sigma$ and $s$.
\end{corollary}

\begin{proof}
Lift $\sigma$ to a $\Gamma$-invariant measure $\widetilde\sigma$ on $G$. A local section of $G\to G/H$ over an open set $\mathcal O$ gives coordinates $\mathcal O\times H$ in which $H$ acts on the second factor. For each nonnegative $\psi\in C_c(\mathcal O)$, define a Radon measure $\sigma_\psi$ on $H$ by
$$
  \sigma_\psi(f)= \int_{\mathcal O\times H}\psi(y)f(h)\, d\widetilde\sigma(y,h) \qquad(f\in C_c(H)).
$$
Since this construction commutes with right translation by elements of $H$, $\sigma_\psi$ inherits the invariance and scaling properties of $\sigma$, and $\sigma*dk_H$ determines $\sigma_\psi*dk_H$. As averaging over $K_H$ leaves the projection to $\HH^d$ unchanged, Lemma~\ref{lem:poisson-H} recovers each nonzero $\sigma_\psi$ as well as $s$ from this projection. Varying $\psi$ and the local section determines $\widetilde\sigma$ and hence $\sigma$.
\end{proof}

\begin{proof}[Proof of the BR assertion of Theorem~\ref{th:main}]
As shown in the proof of Theorem~\ref{th:rotated}, the $m_j^{\BR}$ are uniformly bounded on compact sets. Let $\nu$ be any \wstar\ subsequential limit. By that theorem,
$$
  \nu*dk_H=m^{\BR}*dk_H.
$$
The measure $\nu$ inherits the $M_H$- and $U$-invariance of the $m_j^{\BR}$. Since $s_j\to \delta-(n-d)$ by Theorem~\ref{th:rotated}, passing to the limit in \eqref{eq:scaling} gives
$$
  (a_t)_*\nu=e^{(n-1-\delta)t}\nu.
$$
The ambient BR measure has the same invariance and scaling properties. Hence Corollary~\ref{lem:poisson}, applied with $s=\delta-(n-d)$, gives $\nu=m^{\BR}$.
\end{proof}

\subsection*{Critical exponents and base eigenfunctions}
The convergence of the critical exponents, obtained in Theorem~\ref{th:rotated}, can also be read off directly from the BR equidistribution in Theorem~\ref{th:main}. The frame flow $a_t$ preserves the Haar and BMS measures, whereas it rescales the BR measures by \eqref{eq:scaling}. Fix $t>0$ and choose a nonnegative $f\in C_c(\GaG)$ with $m^{\BR}(f)>0$. By BR equidistribution, $m_j^{\BR}(f)>0$ for all sufficiently large $j$, and
\begin{equation}\label{eq:br-exponents}
  e^{(d-1-s_j)t} =\frac{\int f(xa_t)\,dm_j^{\BR}(x)}{m_j^{\BR}(f)} \to\frac{\int f(xa_t)\,dm^{\BR}(x)}{m^{\BR}(f)} =e^{(n-1-\delta)t}.
\end{equation}
Taking logarithms and dividing by $t$ gives
$$
  d-1-s_j\to n-1-\delta,\qquad s_j\to\delta-(n-d).
$$
In view of \eqref{eq:section-dimension}, this also gives the asserted limit for the Hausdorff dimensions of the slices $\Lambda\cap C_j$ and completes the proof of Theorem~\ref{th:dimension}.

\begin{corollary}[Base eigenfunctions]\label{cor:base}
Under the hypotheses for BR equidistribution in Theorem~\ref{th:main}, for every $f\in C_c(M)$ we have
$$
  \frac{1}{\mathsf{Av}(\phi_j)}\int_{S_j}(f\circ\iota_j)\phi_j\,d\bar V_j \to\int_M f\phi_0\,d\vol.
$$
\end{corollary}

\begin{proof}
Since $K$ is compact, $f\circ p$ has compact support for every $f\in C_c(M)$. Hence
$$
  \frac{1}{\mathsf{Av}(\phi_j)}\int_{S_j}(f\circ\iota_j)\phi_j\,d\bar V_j =m_j^{\BR}(f\circ p)\to m^{\BR}(f\circ p)=\int_M f\phi_0\,d\vol.
$$
The two equalities follow from the projection formulas in Section~\ref{sec:prelim}, and the convergence from BR equidistribution.
\end{proof}

\subsection*{The upper bounds for the critical exponents}
\begin{proof}[Proof of \eqref{eq:exponent-upper-low}]
Let $d=2$ or $3$. We no longer assume \eqref{eq:low-dim}. Suppose that a subsequential limit $s$ exceeds the corresponding maximum in \eqref{eq:exponent-upper-low}. Choose $s_0$ strictly between this maximum and $s$. Then \eqref{eq:surface-gap} holds along the subsequence after discarding finitely many indices. The proof of Proposition~\ref{prop:br-mean} gives $\inf_j \mathsf{Av}(\phi_j)>0$ along this subsequence.

As in the proof of Theorem~\ref{th:rotated}, after passing to a further subsequence we have
$$
  m_j^{\BR}*dk_H\to\phi_\infty\,m,\qquad 0\ne\phi_\infty\in L^2(m)^{K_H}.
$$
Since $s_j\to s$, passing to the limit in \eqref{eq:rotated-circle} gives
$$
  {\mathsf T}_t\phi_\infty=\varphi_s(t)\phi_\infty\qquad(t>0).
$$

We derive a contradiction directly from the Roblin--Winter mixing formula, which applies even when $\delta-(n-d)\leq\rho$. Choose a real $f\in C_c(\GaG)^{K_H}$ with $\langle f,\phi_\infty\rangle_m\ne0$. Write $f$ as the sum of its projection onto $\CC\phi_\infty$ and a vector orthogonal to $\phi_\infty$. For the latter we use positivity of the spherical functions for real parameters and the principal series bound in \eqref{eq:sph}. Thus
$$
  \langle {\mathsf T}_tf,f\rangle_m \geq \varphi_s(t)\frac{|\langle f,\phi_\infty\rangle_m|^2}{\|\phi_\infty\|_2^2} -\varphi_\rho(t)\|f\|_2^2.
$$
After multiplication by $e^{(d-1-s)t}$ the right-hand side has a positive limit by \eqref{eq:sph}, whereas the left-hand side tends to zero by \eqref{eq:winter-spherical} since $d-1-s<n-1-\delta$.
\end{proof}

\section{Equidistribution of Bowen--Margulis--Sullivan measures}\label{sec:bms}

We return to the hypotheses of Section~\ref{sec:nonconcentration}, so that $s_j\geq s_0>\rho$ as in \eqref{eq:surface-gap}. By Section~\ref{sec:br},
$$
  m_j^{\BR}\to m^{\BR},\qquad s_j\to \delta-(n-d).
$$
Let $\varrho$ be a \wstar\ limit of $m_j^{\BMS}$. To prove that $\varrho=m^{\BMS}$, it suffices to show that
$$
  \varrho*\mu^U_{\delta-(n-d)}\ll m^{\BR}.
$$
Indeed, the forward translates of this average converge to $m^{\BMS}$ by Theorem~\ref{th:winter} and to $\varrho$ because the frame flow preserves $\varrho$ and contracts $U$ (Lemma~\ref{lem:recover}). We prove absolute continuity using the second averaging identity of the introduction (Lemma~\ref{lem:transfer}), BR equidistribution and the $L^p$ bound \eqref{two}.

Identify $U$ with $\RR^{d-1}$ by $r\mapsto u_r$ and write $du=dr$. Recall that for $s>\rho=(d-1)/2$,
$$
  \kappa_s=\int_{\RR^{d-1}}(1+|r|^2)^{-s}\,dr,\qquad d\mu^U_s(r)=\kappa_s^{-1}(1+|r|^2)^{-s}\,dr.
$$
In the upper half-space model $o=(0,1)$ and $u_ro=(r,1)$, so $\beta_0(u_ro,o)=\log(1+|r|^2)$. Hence for any $g\in G$,
$$
  d\mu^U_s(u)=\kappa_s^{-1}e^{-s\beta_0(uo,o)}\,du =\kappa_s^{-1}e^{-s\beta_{g^-}(guo,go)}\,du.
$$
For a positive measure $\sigma$ on $\GaG$ and $f\geq0$, write
$$
  (\sigma*\mu^U_s)(f) =\int_U\int_{\GaG}f(xu)\,d\sigma(x)\,d\mu^U_s(u).
$$
Conjugation by $M_H$ acts orthogonally on $U$. Thus $\mu^U_s$ is invariant under this action, and $\sigma*\mu^U_s$ is right $M_H$-invariant whenever $\sigma$ is.

\begin{lemma}\label{lem:transfer}
For $s_j>\rho$, we have
\begin{equation}\label{eq:transfer}
  \tau_j:=m_j^{\BMS}*\mu^U_{s_j}=\mathsf{Av}(\phi_j)\,\phi_j\,m_j^{\BR}, \qquad \tau_j*dk_H=\phi_j^2\,m_j.
\end{equation}
\end{lemma}

\begin{proof}
Fix $j$, set $s=s_j$, and choose the Patterson--Sullivan density $(\nu_z)$ of $\Delta_j$ with $\|\nu_z\|=\phi_j(z)$. Since both sides of the first identity are right $M_H$-invariant, it suffices to compare their projections to $y_jH/M_H=\operatorname{T}^1 S_j$. Indeed, for $m_0\in M_H$,
$$
  gm_0uM_H=g(m_0um_0^{-1})M_H.
$$
Since $\mu_s^U$ is invariant under conjugation by $M_H$, the average of a function $f$ on $\operatorname{T}^1 \HH^d$, given by $\int_U f(guM_H)\,d\mu^U_s(u)$, is independent of the choice of frame above the vector $gM_H$.

By Lemma~\ref{lem:br-coordinates} and the normalization in \eqref{eq:surface-br}, the measure on $\operatorname{T}^1\HH^d$ corresponding to $\mathsf{Av}(\phi_j)\,\phi_j\,m_j^{\BR}$ has the following expression in coordinates $(z,\xi)$:
$$
  \frac{\phi_j(z)}{V_j}\,d\nu_z(\xi)\,d\vol(z) =\frac1{V_j}\left(\int_{\partial_\infty\HH^d} e^{s(\beta_\xi(o,z)+\beta_\eta(o,z))}\,d\nu_o(\eta)\right) d\nu_o(\xi)\,d\vol(z).
$$
The measure $\nu_o$ has no atoms. Indeed, if $\eta$ were an atom, then along a ray $z_t$ to $\eta$ in the lifted convex core we would have $\phi_j(z_t)\geq\nu_{z_t}(\{\eta\}) =e^{st}\nu_{z_0}(\{\eta\})$, contradicting boundedness on $\core(S_j)$.

Fix $\xi\ne\eta$ and choose $g\in H$ with $g^+=\xi$ and $g^-=\eta$. Set $g_t=ga_t$. The map $(t,r)\mapsto z=g_tu_ro$ identifies $\RR\times\RR^{d-1}$ with $\HH^d$. Since $a_tu_ro=(e^tr,e^t)$, the volume element is
$$
  d\vol(z)=\frac{e^{(d-1)t}e^t}{e^{dt}}\,dt\,dr =dt\,dr.
$$
The forward endpoint of $g_tu_r$ is still $\xi$. By the cocycle identity and equivariance,
$$
  \begin{aligned}
    \beta_\xi(o,g_tu_ro) &=\beta_\xi(o,g_to)+\beta_\infty(o,u_ro) =\beta_\xi(o,g_to),\\
    \beta_\eta(o,g_tu_ro) &=\beta_\eta(o,g_to)-\beta_0(u_ro,o).
  \end{aligned}
$$
Consequently,
$$
  e^{s(\beta_\xi(o,z)+\beta_\eta(o,z))}\,d\vol(z) =\kappa_s\,e^{s(\beta_\xi(o,g_to)+\beta_\eta(o,g_to))} \,dt\,d\mu^U_s(r).
$$
Since $\beta_\eta(o,g_to)=\beta_\eta(o,go)-t$, the measure
$$
  e^{s(\beta_\xi(o,g_to)+\beta_\eta(o,g_to))} \,d\nu_o(\xi)\,d\nu_o(\eta)\,dt
$$
is, up to scale, the BMS measure in Hopf coordinates on $\operatorname{T}^1\HH^d$. The average over $U$ commutes with the left action of $\Delta_j$. Thus the two measures are proportional on $\operatorname{T}^1 S_j$ and hence so are their $M_H$-invariant lifts to $y_jH$. By $K_H$-invariance of $\phi_j$ and \eqref{eq:surface-br},
$$
  (\mathsf{Av}(\phi_j)\,\phi_j\,m_j^{\BR})*dk_H =\mathsf{Av}(\phi_j)\,\phi_j(m_j^{\BR}*dk_H)=\phi_j^2\,m_j.
$$
The last measure has mass one. Since $\tau_j$ also has mass one, both identities in \eqref{eq:transfer} follow.
\end{proof}

\begin{lemma}\label{lem:recover}
Let $\varrho$ be an $A$-invariant probability measure on $\GaG$. If $\varrho*\mu^U_s\ll m^{\BR}$ for some $s>\rho$, then $\varrho=m^{\BMS}$.
\end{lemma}

\begin{proof}
Write $\tau=\varrho*\mu^U_s=g\,m^{\BR}$. Since $m^{\BR}(g)=1$, \eqref{eq:winter-br-bms} gives, for $f\in C_c(\GaG)$,
$$
  \int_{\GaG} f(xa_t)\,d\tau(x) =\int_{\GaG} f(xa_t)g(x)\,dm^{\BR}(x) \to m^{\BMS}(f).
$$
On the other hand, $u_ra_t=a_tu_{e^{-t}r}$. By $A$-invariance of $\varrho$ and dominated convergence,
$$
  \int_{\GaG} f(xa_t)\,d\tau(x) =\int_{\RR^{d-1}}\int_{\GaG} f(xu_{e^{-t}r})\,d\varrho(x)\,d\mu^U_s(r) \to\varrho(f).
$$
Comparing the two limits proves the lemma.
\end{proof}

\subsection*{Limits of the horospherical averages}
We now verify the absolute continuity required in Lemma~\ref{lem:recover}.

\begin{lemma}\label{lem:bms-moment}
Let $p>2$ be as in Proposition~\ref{prop:br-mean}. Every \wstar\ limit of $\tau_j$ has a density in $L^{p-1}(m^{\BR})$ with respect to $m^{\BR}$.
\end{lemma}

\begin{proof}
By \eqref{eq:transfer}, the density of $\tau_j$ with respect to $m_j^{\BR}$ is $\mathsf{Av}(\phi_j)\,\phi_j$. Since $\phi_j$ is $K_H$-invariant and $\mathsf{Av}(\phi_j)\leq1$, it follows from \eqref{eq:surface-br} and Proposition~\ref{prop:br-mean} that
$$
  \int_{y_jH}(\mathsf{Av}(\phi_j)\,\phi_j)^{p-1}\,dm_j^{\BR} =\mathsf{Av}(\phi_j)^{p-2}\int_{S_j}\phi_j^p\,d\bar V_j\ll1.
$$
Let $q=(p-1)/(p-2)$ be the conjugate exponent of $p-1$. By H\"older's inequality, for every $f\in C_c(\GaG)$,
$$
  |\tau_j(f)|\leq C\|f\|_{L^q(m_j^{\BR})}
$$
with $C$ independent of $j$. Hence, along any subsequence for which $\tau_j\to\tau$, BR equidistribution gives
$$
  |\tau(f)|\leq C\|f\|_{L^q(m^{\BR})}.
$$
Since $C_c(\GaG)$ is dense in $L^q(m^{\BR})$, the map $f\mapsto\tau(f)$ extends to a bounded linear functional on $L^q(m^{\BR})$. By the duality $(L^q(m^{\BR}))^*=L^{p-1}(m^{\BR}),$ there exists $h\in L^{p-1}(m^{\BR})$ such that
$$
  \tau(f)=\int_{\GaG}fh\,dm^{\BR} \qquad(f\in C_c(\GaG)).
$$
Hence $\tau=h\,m^{\BR}$.
\end{proof}

\begin{proof}[Proof of the BMS assertion of Theorem~\ref{th:main}]
All the probability measures $m_j^{\BMS}$ are supported on the compact set $\supp m^{\BMS}$. Suppose that $m_j^{\BMS}\to\varrho$ along a subsequence in the \wstar\ topology. Then $\varrho$ is an $A$-invariant probability measure.

By Theorem~\ref{th:rotated} and our choice of $s_0$,
$$
  s_j\to \delta-(n-d)>\rho,\qquad (1+|r|^2)^{-s_j}\leq(1+|r|^2)^{-s_0}
$$
for all sufficiently large $j$. As the majorant is integrable, $\mu^U_{s_j}\to\mu^U_{\delta-(n-d)}$ in total variation. For each fixed $r$ and $f\in C_c(\GaG)$, $x\mapsto f(xu_r)$ is again in $C_c(\GaG)$. Replacing $\mu^U_{s_j}$ by $\mu^U_{\delta-(n-d)}$ and applying dominated convergence in $r$ gives
$$
  \tau_j\to\varrho*\mu^U_{\delta-(n-d)}.
$$

By Lemma~\ref{lem:bms-moment}, $\varrho*\mu^U_{\delta-(n-d)}\ll m^{\BR}$. Lemma~\ref{lem:recover} therefore gives $\varrho=m^{\BMS}$.
\end{proof}

It follows that $\tau_j\to m^{\BMS}*\mu^U_{\delta-(n-d)}$. Averaging over $K_H$ in \eqref{eq:transfer}, we obtain the following \wstar\ convergence of probability measures on $\GaG$:
\begin{equation}\label{eq:bms-projected-square}
  \phi_j^2\,m_j\to (m^{\BMS}*\mu^U_{\delta-(n-d)})*dk_H.
\end{equation}

\subsection*{The squares of the base eigenfunctions}
The identity in Lemma~\ref{lem:transfer} has an ambient counterpart. The $L^2(m)$ density $\phi_*$ of $m^{\BR}*dk_H$ now plays the role of $\phi_j$. We use a $K_H$-invariant Borel representative of $\phi_*$, which is unique $m^{\BR}$-almost everywhere since $m^{\BR}*dk_H\ll m$.

\begin{proposition}\label{prop:squares}
If $\delta-(n-d)>(d-1)/2$, then
$$
  m^{\BMS}*\mu^U_{\delta-(n-d)} =\frac{\phi_*}{\|\phi_*\|_{L^2(m)}^2}\,m^{\BR}.
$$
\end{proposition}
\begin{proof}
Set $s=\delta-(n-d)>\rho$. We first construct on almost every oriented $d$-plane $P$ a conformal density of exponent $s$ playing the role of the intrinsic Patterson--Sullivan density in Lemma~\ref{lem:transfer}.

In the coordinates $(P,z,\xi)=(\tilde P_g,go,g^+)$ on $G/M_H$, normalize the invariant measure $dP$ on $G/H$ so that the projection of the lift of $m$ to $G/K_H$ is $dP\,d\vol_P(z)$. Since averaging over $K_H$ preserves $(P,z)$, Proposition~\ref{lem:spec} gives the following disintegration of the lift of $m^{\BR}$ on $G/M_H$:
\begin{equation}\label{eq:disintegration}
  dP\,d\vol_P(z)\,d\nu_{P,z}(\xi),\qquad \|\nu_{P,z}\|=\phi_*(P,z).
\end{equation}

For almost every $P$, the corresponding measure on the coset of $H$ over $P$ inherits the $M_H$- and $U$-invariance of $m^{\BR}$ and its scaling under $A$, since these actions preserve $P$. This follows from uniqueness of disintegration, first for a countable dense subgroup of $M_HAU$ and then by continuity.

Hence, by \eqref{eq:plane-br} in the proof of Lemma~\ref{lem:poisson-H}, we may choose $(\nu_{P,z})_{z\in P}$ so that
$$
  d\nu_{P,z}(\xi)=e^{s\beta_\xi(w,z)}\,d\nu_{P,w}(\xi) \qquad(w,z\in P).
$$
This choice is measurable by \eqref{eq:local-br} and $\Gamma$-equivariant by uniqueness, after discarding a $\Gamma$-invariant null set of planes.

We claim that $\nu_{P,z}$ has no atoms for almost every $P$. By $K_H$-invariance of $\phi_*$,
\begin{equation}\label{eq:mass-phi}
  \int_{\GaG}\phi_*\,dm^{\BR} =\int_{\GaG}\phi_*\,d(m^{\BR}*dk_H) =\|\phi_*\|_{L^2(m)}^2<\infty.
\end{equation}
Set $B([g])=\nu_{P,z}(\{g^+\})$. By conformality,
$$
  0\leq B\leq\phi_*,\qquad B(xa_t)=e^{st}B(x).
$$
On the other hand, by \eqref{eq:scaling},
$$
  e^{st}\int B\,dm^{\BR} =\int B(xa_t)\,dm^{\BR}(x) =e^{(d-1-s)t}\int B\,dm^{\BR}.
$$
Since $2s>d-1$, the integral vanishes. Hence, by \eqref{eq:disintegration}, for almost every $(P,z)$,
$$
  0=\int_{\partial_\infty P}\nu_{P,z}(\{\xi\})\,d\nu_{P,z}(\xi) =\sum_{\xi\in\partial_\infty P}\nu_{P,z}(\{\xi\})^2.
$$
The claim follows by conformality.

We now apply the calculation of Lemma~\ref{lem:transfer} on each such plane. For $\xi\ne\eta$ in $\partial_\infty P$, consider the measure given in Hopf coordinates by
$$
  dP\,e^{s(\beta_\xi(w,z)+\beta_\eta(w,z))} \,d\nu_{P,w}(\xi)\,d\nu_{P,w}(\eta)\,db,
$$
where $w\in P$, $z$ lies on the geodesic from $\eta$ to $\xi$, and $b=\beta_\eta(w,z)$. By conformality, this measure is independent of $w$ and $\Gamma$-invariant. Lifting by Haar probability on $M_H$, we obtain an $A$-invariant measure $\sigma$ on $\GaG$.

Since $\phi_*(P,z)=\|\nu_{P,z}\|$ and the diagonal $\xi=\eta$ has zero measure, the same change of variables as in Lemma~\ref{lem:transfer} gives
$$
  \phi_*\,m^{\BR}=\kappa_s\,\sigma*\mu^U_s.
$$
Here Tonelli's theorem allows us to perform the calculation for nonnegative test functions before establishing finiteness of $\sigma$. Taking total masses and using \eqref{eq:mass-phi}, we obtain
$$
  \kappa_s\|\sigma\|=\|\phi_*\|_{L^2(m)}^2.
$$
In particular, $\sigma$ is finite and nonzero. Since $\sigma*\mu^U_s\ll m^{\BR}$, Lemma~\ref{lem:recover} gives $\sigma/\|\sigma\|=m^{\BMS}$. Consequently,
\[
  m^{\BMS}*\mu^U_s =\frac{\phi_*}{\|\phi_*\|_{L^2(m)}^2}\,m^{\BR}.\qedhere
\]
\end{proof}

\begin{corollary}\label{cor:squares}
Under the hypotheses for BR equidistribution in Theorem~\ref{th:main}, we have
$$
  \phi_j^2\,m_j\to \frac{\phi_*^2}{\|\phi_*\|_{L^2(m)}^2}\,m.
$$
\end{corollary}

\begin{proof}
By $K_H$-invariance of $\phi_*$ and Proposition~\ref{prop:squares},
$$
  (m^{\BMS}*\mu^U_{\delta-(n-d)})*dk_H =\frac{\phi_*}{\|\phi_*\|_{L^2(m)}^2}(m^{\BR}*dk_H) =\frac{\phi_*^2}{\|\phi_*\|_{L^2(m)}^2}\,m.
$$
The assertion now follows from \eqref{eq:bms-projected-square}.
\end{proof}
\section{Closed geodesics with trivial holonomy}\label{sec:holonomy}

Throughout this section, we assume that $n=3$ and $\delta>\tfrac32+\theta$. Let $S_j$ be any sequence of distinct closed geodesic planes meeting $M^*$, with $\iota_j:S_j\to M$ as in Section~\ref{sec:prelim}. We now allow $S_j$ to be compact, in which case $\core(S_j)=S_j$, $s_j=1$ and $m_j^{\BMS}=m_j$.

Let $c$ be an oriented primitive closed geodesic in $M$ of length $\ell(c)$. Parallel transport once around $c$ induces a rotation of its normal plane, called the \emph{holonomy} of $c$. If the first vector of a frame $x\in\GaG$ is tangent to $c$ in the positive direction, the holonomy is the unique $k_c\in M_0=\SO(2)$ such that
$$
  xa_{\ell(c)}=xk_c.
$$
Since $M_0$ is abelian and centralizes $A$, $k_c$ is independent of the choice of $x$.

We call $xA$ a \emph{frame lift} of $c$. If $k_c$ has finite order $q$, the least period of $xA$ is $q\ell(c)$. Thus $c$ has trivial holonomy precisely when its frame lifts have least period $\ell(c)$. In this case the lifts form a circle of periodic orbits $xkA$, $k\in M_0$. We denote by $m_{xA}$ the Haar probability measure on $xA$:
$$
  m_{xA}(f)=\frac1{\ell(c)}\int_0^{\ell(c)}f(xa_t)\,dt.
$$

Every component of $\partial\core(M)$ carries infinitely many primitive closed geodesics with trivial holonomy, since its unit normal is parallel. All their frame lifts, however, lie over the boundary. The equidistribution of BMS measures in Theorem~\ref{th:main} allows us to choose such geodesics on the $S_j$ whose individual frame lifts equidistribute on the entire nonwandering set $\supp m^{\BMS}$ of the frame flow.

\begin{theorem}\label{th:trivial-holonomy}
There exist pairwise distinct primitive closed geodesics $\gamma_j$ in $M$ with trivial holonomy such that $\gamma_j\subset\iota_j(S_j)$ for each $j$ and, for every choice of frame lifts $x_jA$ of $\gamma_j$,
$$
  m_{x_jA}\to m^{\BMS}.
$$
In particular, the orbits $x_jA$ become dense in $\supp m^{\BMS}$.
\end{theorem}

\subsection*{Counting geodesics with prescribed distribution}

Let $\mathcal P(T)$ denote the set of oriented primitive closed geodesics in $M$ of length at most $T$. By the holonomy equidistribution theorem of Margulis--Mohammadi--Oh \cite[Theorem~1.1]{MMOhol},
$$
  \frac1{\#\mathcal P(T)} \sum_{c\in\mathcal P(T)}\mathrm{Dirac}_{k_c}\to dk_0,
$$
where $\mathrm{Dirac}_{k_c}$ is the unit mass at $k_c$ and $dk_0$ is Haar probability on $M_0$. Since $dk_0$ has no atoms, geodesics with trivial holonomy have density zero:
$$
  \frac{\#\{c\in\mathcal P(T):k_c=e\}}{\#\mathcal P(T)}\to0.
$$
The theorem gives the asymptotic proportion of holonomies in any fixed arc about the identity, but no lower bound for the number of geodesics with trivial holonomy. We obtain such a bound even when we prescribe the distribution of every frame lift.

For a \wstar\ neighborhood $\mathcal U$ of $m^{\BMS}$ in the space of probability measures on $\GaG$, set
$$
  N_{\mathcal U}(T)= \#\{c\in\mathcal P(T):k_c=e,\ m_{xA}\in\mathcal U \text{ for every frame lift }xA\text{ of }c\}.
$$
For instance, given $f_1,\ldots,f_r\in C_c(\GaG)$ and $\varepsilon>0$, we may require that
$$
  \left|\frac1{\ell(c)}\int_0^{\ell(c)}f_i(xa_t)\,dt -m^{\BMS}(f_i)\right|<\varepsilon \qquad(1\leq i\leq r)
$$
for every choice of the initial frame $x$ along $c$.

\begin{theorem}\label{th:count-trivial-holonomy}
For every \wstar\ neighborhood $\mathcal U$ of $m^{\BMS}$,
$$
  \liminf_{T\to\infty}\frac{\log N_{\mathcal U}(T)}{T} \geq\delta-1.
$$
\end{theorem}

Without the condition on the frame lifts, a single component of $\partial\core(M)$ already gives a larger exponent. By the prime geodesic theorem \cite[Theorem~5.2]{Roblin}, it contributes asymptotically $e^T/T$ primitive closed geodesics with trivial holonomy, and $1>\delta-1$. Since $m^{\BMS}(p^{-1}(M^*))>0$ and none of their frame lifts meets $p^{-1}(M^*)$, this entire family is excluded from $N_{\mathcal U}(T)$ as soon as $\mathcal U$ is sufficiently small.

For an open set $\mathcal O\subset\GaG$, let $N_{\mathcal O}(T)$ count the geodesics in $\mathcal P(T)$ with trivial holonomy for which every frame lift meets $\mathcal O$.

\begin{corollary}\label{cor:count-trivial-holonomy}
For every open set $\mathcal O\subset\GaG$ meeting $\supp m^{\BMS}$, we have
$$
  \liminf_{T\to\infty}\frac{\log N_{\mathcal O}(T)}{T} \geq\delta-1.
$$
For every $\varepsilon>0$, the same bound holds if we require every frame lift to be $\varepsilon$-dense in $\supp m^{\BMS}$.
\end{corollary}

\begin{proof}
By lower semicontinuity of $\mu\mapsto\mu(\mathcal O)$, the set $\mathcal U=\{\mu:\mu(\mathcal O)>0\}$ is a \wstar\ neighborhood of $m^{\BMS}$. Since $N_{\mathcal O}(T)\geq N_{\mathcal U}(T)$, the first assertion follows from Theorem~\ref{th:count-trivial-holonomy}.

For the second, cover the compact set $\supp m^{\BMS}$ by finitely many open balls of radius $\varepsilon/2$ centered in it and apply the same theorem to the intersection of the corresponding neighborhoods.
\end{proof}

\subsection*{Closed geodesics on a fixed plane}

The exponent $\delta-1$ in Theorem~\ref{th:count-trivial-holonomy} arises as the limit of the growth rates $s_j$ of closed geodesics on the $S_j$. We first let $T\to\infty$ with $j$ fixed.

We use the parametrization $S_j=\Delta_j\backslash\HH^2$ of Section~\ref{sec:prelim}. Since $M_H=\{e\}$, we have
$$
  \operatorname{T}^1 S_j=y_jH\subset\GaG.
$$
Thus a closed geodesic on $S_j$ gives a periodic frame orbit in $\GaG$. If its projection to $M$ is primitive, the frame returns after a single circuit, so the projected geodesic has trivial holonomy.

Let $\mathcal P_j(T)$ denote the set of oriented primitive closed geodesics on $S_j$ of length at most $T$. For $c\in\mathcal P_j(T)$, let $\lambda_c$ be normalized arclength on the corresponding periodic $A$-orbit in $y_jH$.

\begin{lemma}\label{lem:plane-geodesics}
For every \wstar\ neighborhood $\mathcal V$ of $m_j^{\BMS}$ in the space of probability measures on $\GaG$,
$$
  \#\{c\in\mathcal P_j(T):\iota_j(c)\text{ is primitive in }M,\; \lambda_c\in\mathcal V\} \sim\frac{e^{s_jT}}{s_jT} \qquad(T\to\infty).
$$
After discarding finitely many geodesics on $S_j$, at most two of the remaining ones project to any given oriented primitive closed geodesic in $M$.
\end{lemma}

\begin{proof}
By Roblin's theorem \cite[Theorem~5.2 and Corollary~5.3]{Roblin},
\begin{equation}\label{rob}
  \#\mathcal P_j(T)\sim\frac{e^{s_jT}}{s_jT},\qquad \frac1{\#\mathcal P_j(T)}\sum_{c\in\mathcal P_j(T)}\lambda_c \to m_j^{\BMS},
\end{equation}
where the convergence holds against bounded continuous functions.

We show that all but a negligible proportion of these geodesics satisfy both conditions in the lemma.

\smallskip\noindent\emph{Distribution of individual geodesics.}
For $f\in C_c(\GaG)$, set
$$
  F=f-m_j^{\BMS}(f),\qquad F_R(x)=\frac1R\int_0^R F(xa_t)\,dt.
$$
By $A$-invariance of $\lambda_c$ and Cauchy--Schwarz,
$$
  |\lambda_c(f)-m_j^{\BMS}(f)|^2 =|\lambda_c(F_R)|^2\leq\lambda_c(|F_R|^2).
$$
Averaging over $c$ and applying \eqref{rob} to $|F_R|^2$ for fixed $R$, we obtain
$$
  \limsup_{T\to\infty}\frac1{\#\mathcal P_j(T)} \sum_{c\in\mathcal P_j(T)} |\lambda_c(f)-m_j^{\BMS}(f)|^2 \leq\int |F_R|^2\,dm_j^{\BMS}.
$$
By Sullivan's theorem \cite[Theorem~14]{SulDensity}, the geodesic flow on $\operatorname{T}^1 S_j$ is ergodic for $m_j^{\BMS}$. Since $m_j^{\BMS}(F)=0$, the right-hand side tends to zero as $R\to\infty$ by the mean ergodic theorem.

Choose $f_1,\ldots,f_r\in C_c(\GaG)$ and $\varepsilon>0$ so that the inequalities $|\mu(f_i)-m_j^{\BMS}(f_i)|<\varepsilon$ for $1\leq i\leq r$ imply $\mu\in\mathcal V$. By Chebyshev's inequality,
$$
  \begin{aligned}
    &\frac{\#\{c\in\mathcal P_j(T):\lambda_c\notin\mathcal V\}} {\#\mathcal P_j(T)}\\
    &\qquad\leq\frac1{\varepsilon^2} \sum_{i=1}^r\frac1{\#\mathcal P_j(T)} \sum_{c\in\mathcal P_j(T)} |\lambda_c(f_i)-m_j^{\BMS}(f_i)|^2\to0.
  \end{aligned}
$$

\smallskip\noindent\emph{Primitivity and multiplicity under projection.}
Regard $P=\tilde P_{g_j}$ as an unoriented plane. Write $\Gamma_P$ for its stabilizer in $\Gamma$ and $\Gamma_P^+=g_j\widehat\Delta_jg_j^{-1}$ for the subgroup preserving its orientation. Since $[\Gamma_P:\Gamma_P^+]\leq2$, we have
$$
  S_j=\Gamma_P^+\backslash P,\qquad \delta_{\Gamma_P}=\delta_{\Gamma_P^+}=s_j.
$$

We claim that, with finitely many exceptions, each primitive closed geodesic on $S_j$ has a lift $L\subset P$ contained in no other $\Gamma$-translate of $P$. Choose a compact set $B\subset P\cap\hull(\Lambda)$ mapping onto $\core(S_j)$. By \eqref{eq:surface-core},
$$
  P\cap\hull(\Lambda)=\Gamma_P^+B.
$$
If $z\in B\cap\gamma P$ for some $\gamma\in\Gamma$, then $\gamma^{-1}z\in P\cap\hull(\Lambda)$, so $\gamma^{-1}z\in hB$ for some $h\in\Gamma_P^+$. Hence
$$
  \gamma hB\cap B\ne\emptyset,\qquad \gamma hP=\gamma P.
$$
By proper discontinuity, only finitely many distinct translates of $P$ meet $B$. Every closed geodesic on $S_j$ lies in its core and thus has a lift $L$ meeting $B$. If $L$ also lies in a translate $\gamma P\ne P$, then $L=P\cap\gamma P$. There are only finitely many such lines, each giving at most two oriented primitive closed geodesics. This proves the claim.

Discard these exceptional geodesics. If two of the remaining geodesics have the same oriented primitive projection, some $\gamma\in\Gamma$ carries one oriented lift to the other. By the claim, $\gamma P=P$. Since each $\Gamma_P$-orbit of oriented lines splits into at most two $\Gamma_P^+$-orbits, the multiplicity is at most two.

Now suppose that one of the remaining geodesics $c\in\mathcal P_j(T)$ becomes imprimitive in $M$. The primitive element $\beta\in\Gamma_P^+$ corresponding to its oriented lift $L$ then satisfies
$$
  \beta=\alpha^k,\qquad \alpha\in\Gamma,\quad k\geq2.
$$
Since $\alpha$ preserves the axis $L$ of $\beta$, the claim gives $\alpha\in\Gamma_P$. As $\beta$ is primitive in $\Gamma_P^+$, $\alpha$ must reverse the orientation of $P$. Thus $k$ is even and $\alpha^2\in\Gamma_P^+$. Now $\beta=(\alpha^2)^{k/2}$ forces $k=2$.

Fix $w\in B$. Since $L$ meets $B$ and $\alpha$ translates along $L$ by $\ell(c)/2$, we have
$$
  d(w,\alpha w)\leq 2\diam(B)+T/2.
$$
Each such $\alpha$ determines $\beta=\alpha^2$ and hence $c$. For $0<\varepsilon<s_j$, convergence of the Poincar\'e series of $\Gamma_P$ at $s_j+\varepsilon$ therefore bounds the number of these geodesics by
$$
  O_{j,\varepsilon}\bigl(e^{(s_j+\varepsilon)T/2}\bigr) =o\bigl(\#\mathcal P_j(T)\bigr).
$$
This completes the proof.
\end{proof}

\subsection*{Passage to the ambient manifold}

A closed geodesic on $S_j$ singles out one frame lift of its projection to $M$. To treat all the lifts at once, we use an $M_0$-invariant metric $D$ inducing the \wstar\ topology on the space of probability measures on $\GaG$. Indeed, starting with any compatible metric $D_0$ and writing $R_k(x)=xk$, set
$$
  D(\mu,\nu)=\max_{k\in M_0}D_0((R_k)_*\mu,(R_k)_*\nu).
$$
Compactness of $M_0$ and continuity of its action on measures ensure that $D$ induces the same topology as $D_0$. Since $M_0$ centralizes $A$ and preserves $m^{\BMS}$, we have
$$
  D(m_{xkA},m^{\BMS})=D(m_{xA},m^{\BMS}) \qquad(k\in M_0).
$$

\begin{proof}[Proof of Theorem~\ref{th:trivial-holonomy}]
By Lemma~\ref{lem:plane-geodesics}, we may choose a closed geodesic $c_j$ on each $S_j$ whose projection $\gamma_j$ is primitive in $M$ and such that $D(\lambda_{c_j},m_j^{\BMS})<1/j$. We may take their lengths to be strictly increasing.

Each $\gamma_j$ has trivial holonomy, and $\lambda_{c_j}$ is the Haar probability measure on one of its frame lifts. Hence, for every frame lift $x_jA$ of $\gamma_j$,
$$
  D(m_{x_jA},m^{\BMS}) \leq\frac1j+D(m_j^{\BMS},m^{\BMS})\to0
$$
by Theorem~\ref{th:main}. In particular, every open set meeting $\supp m^{\BMS}$ meets $x_jA$ for all sufficiently large $j$.
\end{proof}

\begin{proof}[Proof of Theorem~\ref{th:count-trivial-holonomy}]
Choose a $D$-ball $\mathcal V$ centered at $m^{\BMS}$ and contained in $\mathcal U$. By Theorem~\ref{th:main}, $m_j^{\BMS}\in\mathcal V$ for all sufficiently large $j$. Fix such a $j$. Since $\mathcal V$ is $M_0$-invariant, every geodesic counted in Lemma~\ref{lem:plane-geodesics} for this $\mathcal V$ projects to a geodesic counted by $N_{\mathcal U}(T)$. The multiplicity bound in the lemma gives
$$
  \liminf_{T\to\infty}s_jT e^{-s_jT}N_{\mathcal U}(T)\geq\tfrac12.
$$
Thus, for every sufficiently large $j$,
$$
  \liminf_{T\to\infty}\frac{\log N_{\mathcal U}(T)}{T}\geq s_j.
$$
Letting $j\to\infty$ and applying Theorem~\ref{th:dimension} gives the desired lower bound $\delta-1$.
\end{proof}

\end{document}